\documentclass[11pt,reqno]{amsart}
\usepackage[T1]{fontenc}
\usepackage{lmodern,amsmath,amssymb,mathtools,enumitem,microtype}
\usepackage[letterpaper,textwidth=6.10in,textheight=9.12in,centering]{geometry}
\usepackage[unicode,hidelinks,bookmarksnumbered]{hyperref}
\hypersetup{pdftitle={Orbifold Kähler–Ricci Shrinker Surfaces with Isolated Singularities},
  pdfauthor={Zhenjian Wang},pdfsubject={Differential geometry},
  pdfkeywords={Kähler–Ricci solitons, orbifold surfaces, equivariant compactification,
    Fano fibrations, weighted volume, toric orbifolds, modified K-polystability}}
\numberwithin{equation}{section}
\newtheorem{theorem}{Theorem}[section]
\newtheorem{proposition}[theorem]{Proposition}
\newtheorem{lemma}[theorem]{Lemma}
\newtheorem{corollary}[theorem]{Corollary}
\theoremstyle{definition}
\newtheorem{definition}[theorem]{Definition}
\newtheorem{example}[theorem]{Example}
\theoremstyle{remark}
\newtheorem{remark}[theorem]{Remark}
\setlist[enumerate]{leftmargin=*,itemsep=.28em,topsep=.4em}
\allowdisplaybreaks[1]
\newcommand{\C}{\mathbb C}
\newcommand{\R}{\mathbb R}
\newcommand{\Z}{\mathbb Z}

\newcommand{\PP}{\mathbb P}
\newcommand{\Cs}{\C^*}
\newcommand{\ddc}{\mathrm i\partial\bar\partial}
\newcommand{\dvol}{\mathrm dV}
\newcommand{\sing}{\mathrm{sing}}
\newcommand{\reg}{\mathrm{reg}}
\DeclareMathOperator{\Ric}{Ric}
\DeclareMathOperator{\Aut}{Aut}
\DeclareMathOperator{\Div}{div}
\DeclareMathOperator{\tr}{tr}
\DeclareMathOperator{\Crit}{Crit}
\DeclareMathOperator{\grad}{grad}

\begin{document}
\title[Orbifold K\"ahler--Ricci shrinker surfaces]{Orbifold K\"ahler--Ricci Shrinker Surfaces\\
with Isolated Singularities}
\author[Zhenjian Wang]{Zhenjian Wang}
\address{Hefei National Laboratory, Hefei 230088, China}
\email{wzhj@ustc.edu.cn}
\date{}

\begin{abstract}
We prove that the underlying space of every complete K\"ahler--Ricci
shrinker surface with a nonempty discrete set of quotient singularities
is quasi-projective and simply connected. In the noncompact case a
K\"ahler cut adds a
single rational curve to give a normal rational projective surface.
The boundary curve is nef and semiample. Its self-intersection
determines whether the resulting polarized Fano fibration is
birational or has general fiber $\mathbb P^1$ over the affine line.
The proof uses a count of exceptional circle orbits and requires
no upper curvature bound. We classify rank-two shrinkers by their
normalized moment polygons. In rank one we compute the soliton
speed from intersection numbers and isotropy weights, prove
uniqueness up to dilation for a prescribed action, and characterize
existence by minimization of a weighted Ding functional. We also
construct noncompact examples with no smooth orbifold cover and
one singularity of type $A_{m-1}$ or $D_n$ for all $m\ge2$ and
$n\ge4$, respectively.
\end{abstract}
\maketitle

\section{Introduction and main results}\label{intro}

A complete shrinking K\"ahler--Ricci soliton carries a holomorphic
vector field whose imaginary flow acts by isometries. On a complex
surface this symmetry allows one to study the end of the manifold
by reducing along a circle. We use this observation to compactify
an orbifold shrinker by a single curve. The intersection numbers
of the curve control both the algebraic fibration of the open
surface and the growth of the reduced areas.

For smooth shrinkers, Sun and Zhang \cite[Theorem~1.1 and
Section~3]{SunZ} proved quasi-projectivity and constructed a
polarized Fano fibration. Hallgren and Zhang
\cite[Theorem~A and Section~7]{HZ} established a corresponding
result for singular shrinkers in two geometric limit settings.
Here we start directly from the soliton equation on a complete
orbifold surface with isolated quotient singularities. We do
not assume that the surface arises as a flow limit or admits a
smooth orbifold cover. 

\subsection{Conventions}\label{conventions}
Throughout, $X$ is a connected normal complex surface whose singular
locus is nonempty and consists of isolated quotient singularities.
We equip $X$ with its canonical effective orbifold structure. At
$p\in X_{\sing}$ a uniformizing chart is a ball in $\C^2$ with a
finite group $\Gamma_p\subset\mathrm U(2)$ acting freely off the
origin. Points of $X_{\reg}$ have trivial isotropy. Differential
equations are understood on the uniformizing charts.

An \emph{orbifold K\"ahler--Ricci shrinker} is a triple $(X,g,f)$
consisting of such a surface, a complete orbifold K\"ahler metric
and a smooth real orbifold function satisfying
\begin{equation}\label{eq}
                      \Ric_g+\nabla_g^2 f=g .
\end{equation}
We fix the scale by \eqref{eq}. With
$\omega=\mathrm i g_{i\bar j}\,dz^i\wedge d\bar z^j$ and
$\rho=-\ddc\log\det(g_{i\bar j})$, the equation is equivalent to
\[
 \rho+\ddc f=\omega,\qquad \bar\partial W=0,\qquad
 W=(\nabla f)^{1,0}.
\]
In particular $J\nabla f$ is a real holomorphic Killing field.
Two triples are equivalent if an orbifold biholomorphism
$F\colon X\to X'$ satisfies $F^*g'=g$ and $F^*f'-f$ is constant.

Let $R$ be the real scalar curvature and $\Delta=\tr_g\nabla^2$
the real Laplacian. The trace of \eqref{eq} gives $R+\Delta f=4$.
Taking the divergence and using the contracted Bianchi identity
gives $dR=2\Ric_g(\nabla f,\cdot)$. Hence
$R+|\nabla f|^2-2f$ is constant. We choose the additive constant
in $f$ so that
\begin{equation}\label{norm}
 R+|\nabla f|^2=2f,\qquad \Delta_f f=4-2f,\qquad
 \Delta_f=\Delta-\langle\nabla f,\nabla\cdot\rangle .
\end{equation}
The normalized potential is intrinsic to the metric. Indeed, the
difference of two potentials has parallel gradient. At a singular
point the lifted gradient belongs to $(\C^2)^{\Gamma_p}=\{0\}$.
It therefore vanishes everywhere, and \eqref{norm} fixes the
remaining constant.

\subsection{Algebraicity, topology and the boundary curve}
We use the same symbol $X$ for the orbifold and its underlying
normal complex space. We write $|X|$ for the underlying topological
space in the analytic topology. Statements about rationality,
divisors and algebraic morphisms refer to the coarse surface.
Since all local groups
act freely off the chart centers, the orbifold canonical bundle
corresponds to the canonical $\mathbb Q$-divisor on the coarse
surface.

\begin{theorem}[Algebraicity, simple connectedness and compactification]\label{algebraicity}
Let $(X,g,f)$ be a complete orbifold K\"ahler--Ricci shrinker
surface as above. The complex space $X$ is biholomorphic to a
normal quasi-projective surface with $-K_X$ $\mathbb Q$-ample.
Its underlying topological space is simply connected,
\[
                         \pi_1(|X|)=1.
\]
If $X$ is compact, it is a klt del Pezzo surface.

If $X$ is noncompact, there exist a normal rational projective
surface $Z$ with quotient singularities and a smooth irreducible
rational curve $D\subset Z$ such that
\[
 X\simeq Z\setminus D,\qquad
 D\ \text{is nef and semiample},\qquad
 -K_Z+nD\ \text{is ample for every integer }n\gg1 .
\]
For this algebraic structure the affinization
\[
 \pi\colon X\longrightarrow B_X
       =\operatorname{Spec}\Gamma_{\mathrm{alg}}(X,\mathcal O_X)
\]
is a polarized Fano fibration with soliton vector $J\nabla f$.
Its coordinate ring consists precisely of the holomorphic
functions on $X$ whose translates under the flow of $J\nabla f$
span a finite-dimensional complex vector space. In particular
the affine base is independent of the cutting circle. It has a
unique torus fixed point $o$. Exactly one of the following holds.
\begin{enumerate}[label=\textup{(\roman*)}]
\item If $D^2>0$, then $B_X$ is a normal affine surface and
$\pi$ is birational and an isomorphism over $B_X\setminus\{o\}$.
\item If $D^2=0$, then $B_X\simeq\mathbb A^1$ and $\pi$ is
smooth over $B_X\setminus\{o\}$ with fibers isomorphic to $\PP^1$.
\end{enumerate}
\end{theorem}

The distinction between $\pi_1(|X|)$ and the orbifold fundamental
group is essential. In our setting $\pi_1^{\mathrm{orb}}(X)$ is
isomorphic to $\pi_1(X_{\reg})$ and can be nontrivial, as in
Theorem~\ref{families}\textup{(ii)}. We explain the two groups
in Section~\ref{topology}.

Here $\Gamma_{\mathrm{alg}}$ denotes regular functions for the
algebraic structure supplied by the completion. We use the
definition of a polarized Fano fibration in
\cite[Definitions~2.1, 2.2 and~2.3]{SunZ}, recalled in
Section~\ref{fibration}. The completion is equivariant for a
maximal torus of holomorphic isometries. We fix a circle in this
torus when comparing cuts at different levels. The criterion for
regularity in Proposition~\ref{finitefunctions} compares the
affinizations for different choices of circle and maximal torus.

\subsection{The parameters}
Let $K$ denote the group of holomorphic isometries of $(X,g)$.
We prove in Section~\ref{basic} that for noncompact $X$ the group
$K$ is compact and $r=\operatorname{rank}K^0$ is one or two.
The closure of the flow of $J\nabla f$ can have smaller dimension
than a maximal torus of $K^0$.

\begin{theorem}[Parametrization]\label{main}
The biholomorphic isometry classes of normalized orbifold
K\"ahler--Ricci shrinker surfaces are in bijection with the
disjoint union of the following three sets.
\begin{enumerate}[label=\textup{(\Alph*)}]
\item \textbf{Compact surfaces.}
Isomorphism classes of singular klt del Pezzo surfaces $X$ for
which there exist an algebraic torus $T\subset\Aut X$ and a real
cocharacter $\xi\in\operatorname{Hom}(\Cs,T)\otimes_{\Z}\R$,
possibly zero, such that $(X,0,\xi)$ is K-polystable in the sense
of \cite[Definition~4.10]{BLXZ}.

\item \textbf{Noncompact surfaces of rank two.}
Linear $\mathrm{GL}(2,\Z)$-equivalence classes of full-dimensional
unbounded polygons admitting an irredundant presentation
\[
 P=\bigcap_{j=1}^d\{y\in\R^2:\langle\nu_j,y\rangle\geq-1\}
\]
with primitive integral inward normals. At some vertex the
incident normals $\nu_i,\nu_j$ must satisfy
$|\det(\nu_i,\nu_j)|>1$.

\item \textbf{Noncompact surfaces of rank one.}
Equivariant isomorphism classes of candidate triples $(Z,D,a)$
of Definition~\ref{pair} for which the weighted Ding functional
$\mathcal D$ of Section~\ref{var} attains its infimum on the
class $\mathcal H$ of \eqref{trialgrowth}. Here $Z$ is a normal
rational projective surface, $D$ is a rational curve fixed
pointwise by an effective algebraic $\Cs$-action $a$, and
$X=Z\setminus D$.
\end{enumerate}
In \textup{(C)}, let $Y$ generate the primitive circle of $a$.
The triple determines a unique speed $c>0$ with $J\nabla f=cY$.
For this action any two normalized solutions satisfy
\[
        (g_1,f_1)=a_\lambda^*(g_0,f_0)
        \qquad\text{for some }\lambda\in\R_{>0}.
\]
\end{theorem}

In \textup{(A)} the parameter is the surface alone. In
\textup{(B)} every polygon in the stated class occurs.
In \textup{(C)} the action is part of the data and the existence
condition is analytic. The numerical conditions of
Definition~\ref{pair} determine the speed before one knows whether
the minimum is attained. We do not decide existence for every
candidate or compare inequivalent actions on the same open surface.

An orbifold is \emph{developable} if it admits a smooth orbifold
cover. Li and Wang \cite[Theorem~1.1]{LW} showed that there are
exactly four complete noncompact smooth K\"ahler--Ricci shrinker
surfaces up to scale and biholomorphic isometry. These are also
the universal covers in the developable noncompact case
(Proposition~\ref{quotients}). The following families show that a
single isolated singularity can obstruct the existence of such a
cover.

\begin{theorem}[Nondevelopable shrinkers]\label{families}
There are nondevelopable complete noncompact orbifold
K\"ahler--Ricci shrinker surfaces with a single singular point
and the following invariants.
\begin{enumerate}[label=\textup{(\roman*)}]
\item For every $m\geq2$ there is a rank-two example of type
$A_{m-1}$ with simply connected regular locus.
\item For every $n\geq4$ there is a rank-one example of type
$D_n$ with $\pi_1(X_{\reg})\simeq\Z/2\Z$.
\end{enumerate}
\end{theorem}

The second family arises by an isometric involution on a toric
shrinker. Its noncyclic local group precludes a two-torus of
holomorphic isometries. We compute its weighted volume in
Section~\ref{examples}, where we also give a family of candidate
triples defined by square-free binary forms.

\subsection{Methods and related work}
On compact surfaces the soliton correspondence of Blum, Liu, Xu
and Zhuang \cite{BLXZ} and the uniqueness theorem of Berman and
Witt Nystr\"om \cite{BWN} reduce part \textup{(A)} to a local
regularity question. Section~\ref{compact} proves smoothness and
strict positivity in the quotient charts.

The noncompact argument starts with a maximal torus $T\subset K^0$.
Write $\mathfrak t$ for its Lie algebra and let $b\in\mathfrak t$
generate $J\nabla f$. The action on the anticanonical bundle
fixes the additive constants of the moment map $\Phi$ so that
$\langle\Phi,b\rangle=f-2$. With
$\nu=\Phi_*(\omega^2/(2(2\pi)^2))$, Proposition~\ref{volume}
identifies $b$ as the unique minimizer of
\[
 \mathcal V(\xi)=\int_{\mathfrak t^*}e^{-\langle y,\xi\rangle}\,d\nu(y)
\]
on the open cone of vectors positive on the nonzero recession
directions of $\Phi(X)$. Conlon, Deruelle and Sun
\cite[Theorem~D]{CDS} studied a fixed torus of holomorphic
automorphisms under a bounded Ricci curvature hypothesis.
For smooth shrinkers, see also Conlon and Deruelle \cite{CD}
and Esparza and Zhang \cite[Section~4]{EZ}. Here we work with
a torus of orbifold isometries. Moving the drift Laplacian onto
a cutoff in $f$ avoids estimates on the growth of Killing fields.

The construction of $Z$ starts by choosing a rational direction
close to the soliton direction, as in \cite[Lemma~3.1]{SunZ}.
One needs an upper bound for the critical values of its Hamiltonian.
Compare \cite[Proposition~3.3]{SunZ} and
\cite[Proposition~7.18 and Lemmas~7.19--7.20]{HZ}. On a surface
the sum of the excess stabilizer orders on a regular level is a
nonnegative integer. Each saddle at a positive moment value
decreases this integer by at least one. This proves finiteness of
the critical components before any complexification of the chosen
circle. A cut at a sufficiently high level $A$ then produces the
same complex pair $(Z,D)$ for all such $A$, with reduced class
\[
                  [\omega_A]/(2\pi)=-K_Z+(A-1)D .
\]
The constant term in the reduced area at infinity is
$-(K_Z+D)\cdot D$. Its positivity forces the boundary to be
rational. The linear system of a multiple of $D$ gives the
fibration in Theorem~\ref{algebraicity}. At the other end of
the action, the minimum component attracts a dense open subset
of $X$. We show that this open set retracts onto a point or a
rational curve and that its fundamental group surjects onto
$\pi_1(|X|)$. The proof of Theorem~\ref{algebraicity} is thus
independent of the existence and uniqueness arguments in the
two ranks.

In rank two the measure $\nu$ is lattice Lebesgue measure on
the moment polygon. We prove finiteness of the facets before
applying the toric orbifold correspondence of Li and Zhang
\cite{LZ}. Their uniqueness theorem assumes bounded scalar
curvature. We obtain uniqueness from the moment measure theorem
of Cordero-Erausquin and Klartag \cite{CEK}. For existence we use
the real Monge--Amp\`ere theorem of Collins, Huang, Tong and Xu
\cite[Theorem~2.16]{CHTX}. Its polyhedral hypotheses allow
nonunimodular vertices. Section~\ref{toric} checks extension of
the metric in the corresponding finite charts.

In rank one the circle direction determines the soliton vector
up to a positive scalar. The changes of slope of the reduced area
at the saddle levels give the finite expression
\eqref{localization} for the weighted volume and determine this
scalar. To recover the metric we use a second variational argument.

For smooth noncompact shrinkers Esparza and Zhang
\cite[Theorems~1.1 and~1.2]{EZ} prove a Matsushima theorem and
uniqueness up to biholomorphism. Their argument includes
convexity of the Ding functional and uniqueness for a fixed field
\cite[Proposition~5.24 and Theorem~6.2]{EZ}. In
Sections~\ref{unique} and~\ref{var} we compare a plurisubharmonic
envelope on the open surface with weak geodesics on the compact
reduced curves. Affinity of the curve energies forces equality
in a weighted Poincar\'e inequality at a soliton endpoint. In rank
one this identifies the variation with a real dilation. The same
comparison at a single endpoint yields the variational criterion.

\subsection*{Acknowledgements}
The author is supported by grant NSFC-12301100.

\subsection*{AI disclosure}
The results and arguments presented in this paper were developed
with substantial assistance from ChatGPT~6.3~Astra~Pro. The author has basic knowledge of the K\"ahler–Ricci flow but is not an expert on it. To study the geometry and topology of algebraic surfaces, the author used the K\"ahler–Ricci flow as a primary tool, expecting that the flow limits to simplify the original surface. Since these limits are usually orbifold K\"ahler–Ricci shrinker surfaces, classifying them is essential; that is why the author used ChatGPT to classify orbifold K\"ahler–Ricci shrinker surfaces.

\section{The compact case}\label{compact}

Suppose first that $(X,g,f)$ is compact. The volume form
$e^{-f}\dvol_g$ defines a Hermitian metric on the orbifold bundle
$-K_X$ with curvature $\rho+\ddc f=\omega$. A sufficiently divisible
power has trivial action on the fibers by all local groups and
descends to a line bundle on the coarse space. The orbifold Kodaira
embedding theorem \cite{Baily} gives projectivity of $X$ and
ampleness of $-K_X$. In dimension two, the klt singularities are
precisely the quotient singularities \cite{KM}. Thus $X$ is a
klt del Pezzo surface. Since $-K_X$ is ample, it is in particular
nef and big. Takayama's simple connectedness theorem for weak
Fano varieties \cite[Theorem~1.1]{Takayama} gives
$\pi_1(|X|)=1$. This proves Theorem~\ref{algebraicity} in the
compact case.

The closure of the
flow of $J\nabla f$ is a compact torus. Its representation on the
sections of a very ample anticanonical multiple realizes its
complexification as an algebraic torus in $\Aut X$.

For a klt del Pezzo surface, K-polystability of the triple
$(X,0,\xi)$ in Theorem~\ref{main}\textup{(A)} means equivariant
Ding semistability with weight $s\mapsto e^{-s}$, with equality
on a weakly special equivariant test configuration only for a
product \cite[Definition~4.10]{BLXZ}. By
\cite[Theorem~1.3]{BLXZ}, this condition is equivalent to the
existence of a weak soliton for the given vector field. By
\cite[Theorems~1.3 and~1.4]{BWN}, the anticanonical weight is
continuous, its curvature is a smooth K\"ahler metric on
$X_{\reg}$, and the metric and soliton vector field are jointly
unique modulo automorphisms. We show that the metric is smooth
and positive in the uniformizing charts as well. For orbifold
regularity in the setting of singular flow limits, compare
\cite[Proposition~4.10]{HZ}.

\begin{lemma}\label{smooth}
A weak K\"ahler--Ricci soliton on a klt del Pezzo surface induces
a smooth K\"ahler metric on its canonical orbifold.
\end{lemma}

\begin{proof}
On $X_{\reg}$ write the equation as
$\rho_\omega=\omega+\mathcal L_V\omega$, where $V$ is real
holomorphic and the flow of $JV$ has compact closure $T$.
In this proof invariance refers to $T$. In a punctured uniformizing
ball at a singular point, the lift of $V^{1,0}$ extends across the origin by Hartogs'
theorem. Its value there is fixed by the local group and hence
vanishes.

\smallskip
\noindent\emph{The scalar equation.}
Choose an invariant smooth orbifold volume form $\Omega$ whose
anticanonical curvature $\alpha$ is positive. To construct it,
start with the scaled Fubini--Study weight of a very ample multiple
of $-K_X$. Its pullback to a chart is plurisubharmonic and is
strictly plurisubharmonic off the center. Add to the weight a
small positive multiple of $|z|^2$ times a radial cutoff equal
to one near the center. Strict positivity on the cutoff annulus
persists for a sufficiently small multiple. Averaging the resulting
anticanonical metric in weights over $T$ preserves strict positivity.

Put
\[
 \alpha_v=\alpha+\ddc v,\qquad
 H=\log(\Omega/\alpha^2),\qquad \theta=-\Div_\Omega V,
 \qquad \mathcal L_V\Omega=(\Div_\Omega V)\Omega .
\]
For any smooth invariant $v$ we have
\[
 \iota_{JV}\alpha_v=-\tfrac12 d(\theta+Vv),\qquad
 \mathcal L_V\alpha_v=\ddc(\theta+Vv).
\]
Indeed, write $\Omega=e^{-F}dV$ in local coordinates with constant
coordinate volume $dV$, and set $U=V^{1,0}$. Invariance gives
$\Div_\Omega U=\tfrac12\Div_\Omega V$ and $Uv=\tfrac12 Vv$.
Thus
\[
 \tfrac12(\theta+Vv)=U(F+v)-\partial_i U^i,\qquad
 \tfrac12\partial_{\bar j}(\theta+Vv)=(F+v)_{i\bar j}U^i,
\]
which gives the contraction identity. The Lie derivative identity
follows by differentiating the curvature of $e^{-v}\Omega$.

The difference $u$ of the weak soliton weight and the reference
weight is continuous and invariant, with $\omega=\alpha_u$.
After adding a constant to $u$, the equation on $X_{\reg}$ reads
\begin{equation}\label{compactMA}
 \log(\alpha_u^2/\alpha^2)=H-u-\theta-Vu .
\end{equation}
In fact, applying $\ddc$ shows that the difference between the
two sides is pluriharmonic. On a punctured uniformizing ball it
is the real part of a holomorphic function, since the punctured
ball is simply connected. Hartogs' theorem extends the difference
pluriharmonically across the center, so compactness makes it
constant.

\smallskip
\noindent\emph{Uniform estimates for smooth approximations.}
Choose smooth invariant functions $u_j$ with $\alpha_{u_j}>0$
and $u_j\to u$ uniformly. To see that this is possible, first
replace $u$ by $(1-1/j)u$, so its curvature is bounded below
by $\alpha/j$ in the sense of currents. In disjoint singular
charts mollify the local total weights with radial kernels and
glue to the original weights on fixed annuli. There the weights
are smooth, so for each $j$ the error in their complex Hessians
can be made smaller than $\alpha/(2j)$. Average the differences
from the reference weight over $T$. If $u$ is $C^1$, this
construction also gives uniformly bounded $C^1$ norms.

For fixed $j$ consider the path of equations on invariant functions
\begin{equation}\label{compactpath}
 \log(\alpha_v^2/\alpha^2)=v+t(H-2u_j-\theta-Vv),
 \qquad \alpha_v>0,\quad 0\le t\le1 .
\end{equation}
The solution at $t=0$ is $v=0$. With $\Delta_v=\tr_{\alpha_v}\ddc$
the complex Laplacian, the linearization is $\Delta_v+tV-1$.
It has trivial kernel by the maximum principle and index zero
by elliptic homotopy to $\Delta_v-1$. Its inverse preserves
invariance, which proves openness. We claim that
\[
 \|v\|_\infty\le C,\qquad C^{-1}\alpha\le\alpha_v\le C\alpha
\]
with $C$ independent of $j$ and $t$. Evaluating
\eqref{compactpath} at the extrema of $v$ gives the first bound.
At either extremum of $\theta+Vv$, the contraction identity and
positivity of $\alpha_v$ imply $V=0$. Hence
$\|\theta+Vv\|_\infty\le\|\theta\|_\infty$. This bounds $Vv$,
and \eqref{compactpath} bounds the volume ratio from above and
away from zero.

Differentiating \eqref{compactpath} gives
\[
 \rho_{\alpha_v}
 =2t\alpha_{u_j}+(1-t)(\rho_\alpha+\alpha)-\alpha_v
       +t\mathcal L_V\alpha_v .
\]
Apply the Chern--Lu inequality to the identity map from
$(X,\alpha_v)$ to $(X,\alpha)$ and set $S=\tr_{\alpha_v}\alpha$.
The first term on the right is nonnegative. The last term
contributes
\[
 \frac{t}{S}\langle\mathcal L_V\alpha_v,\alpha\rangle_{\alpha_v}
 =\frac{t}{S}\bigl(-VS+\tr_{\alpha_v}\mathcal L_V\alpha\bigr)
\]
to the lower bound for $\Delta_v\log S$. The fixed tensors are
bounded with respect to $\alpha$, so
\[
 (\Delta_v+tV)\log S\ge -C(1+S).
\]
At a maximum of $\log S-Av$ we use
$(\Delta_v+tV)v=2-S+tVv$ to obtain
$(A-C)S\le C+2A+At\|Vv\|_\infty$.
Fixing $A>C$ and using the bound on $v$ gives a global upper bound
on $S$. Together with the volume ratio estimates this gives
the claimed metric equivalence.

The background Laplacian of $v$ is now bounded. Local $W^{2,p}$
estimates in finitely many charts yield uniform $C^{1,\beta}$
bounds for all $0<\beta<1$. For fixed $j$, the right side of
\eqref{compactpath} is consequently bounded in $C^\beta$.
The complex Evans--Krylov estimate and Schauder estimates give
closedness. Denote the solution at $t=1$ by $v_j$.

\smallskip
\noindent\emph{Identification of the limit.}
We prove the comparison estimate
\[
                 \|v_j-u\|_\infty\le 2\|u_j-u\|_\infty .
\]
Choose $q\le0$ smooth on $X_{\reg}$ and equal to $\log|z|^2$
near each singular point in its uniformizing chart. Then
$\ddc q\ge-C\alpha$, and $Vq$ is bounded because $V$ vanishes
at every center. Subtraction of \eqref{compactpath} at $t=1$
from \eqref{compactMA} gives
\[
 \log(\alpha_u^2/\alpha_{v_j}^2)=u-v_j+2(u_j-u)-V(u-v_j).
\]
For $\epsilon>0$, the maximum of $u-v_j+\epsilon q$ occurs in
$X_{\reg}$. There $\alpha_u\le\alpha_{v_j}+C\epsilon\alpha$
and $V(u-v_j)=-\epsilon Vq$. The left side is at most
$C'\epsilon$ by the uniform lower bound on $\alpha_{v_j}$.
At a maximum of $v_j-u+\epsilon q$ we instead have
$\alpha_u\ge\alpha_{v_j}-C\epsilon\alpha$ and
$V(u-v_j)=\epsilon Vq$, so the left side is at least
$-C'\epsilon$ for small $\epsilon$. Letting $\epsilon\downarrow0$
and using continuity proves the comparison estimate.

The uniform $C^{1,\beta}$ bounds on $v_j$ therefore pass to $u$.
Repeat the approximation with $u_j$ uniformly bounded in $C^1$.
The right side of \eqref{compactpath} at $t=1$ now has a
$C^\beta$ bound independent of $j$. Evans--Krylov gives a uniform
$C^{2,\beta'}$ bound for some $\beta'>0$. The limit has
$\alpha_u\ge C^{-1}\alpha$, and \eqref{compactMA} holds also
at the chart centers by continuity. Elliptic bootstrapping gives
smoothness.
\end{proof}

For $f=-\theta-Vu$ up to a constant, the contraction identity gives
$\nabla f=-2V$. Thus the orbifold metric satisfies \eqref{eq}.
Conversely, an orbifold soliton has full anticanonical volume and
defines a weak soliton on the coarse space by
\cite[Theorem~1.3]{BWN}. An automorphism of the coarse space lifts
locally through the universal covers of punctured quotient charts.
The lift and its inverse extend across the centers by Hartogs'
theorem. Uniqueness modulo automorphisms therefore gives exactly
one normalized class for each surface in
Theorem~\ref{main}\textup{(A)}.

If $\Aut X$ has no nontrivial algebraic torus, the criterion
reduces to the K\"ahler--Einstein case. For nontoric log del Pezzo
surfaces with an effective $\Cs$-action, H\"attig, Hausen and
S\"u\ss~\cite{HHS} give a criterion in terms of polygon integrals.
Every toric log del Pezzo surface admits a soliton by the theorem
of Shi and Zhu \cite{SZhu}.

\section{The weighted volume of a noncompact shrinker}\label{basic}

Assume henceforth that $X$ is noncompact. We adapt the weighted
volume argument of Conlon, Deruelle and Sun
\cite[Section~5.2]{CDS} to a torus of holomorphic isometries.
The anticanonical action fixes the additive constants of the
Hamiltonians. Convexity of the moment image then controls the
Hamiltonians in terms of $f$. By transferring both derivatives in
the drift equation to a cutoff, we avoid any growth assumption
on the Killing fields.

\subsection{The symmetry group}
Deng's scalar curvature estimate \cite[Theorem~1.2]{Deng},
applied with potential $-f$ and $\lambda=-2$ in his conventions,
gives $R\ge0$. Thus $(X,2g,f)$ satisfies the normalization and
scalar curvature lower bound in the growth and finiteness results
of Li and Zhang \cite[Propositions~3.9--3.11]{LZ}. In particular,
$f$ is a quadratic exhaustion, the volume growth is at most
Euclidean, and $\pi_1^{\rm orb}(X)$ is finite. For a minimum
point $p$ of $f$ we obtain
\begin{equation}\label{growth}
 \begin{gathered}
 C^{-1}d_g(p,x)^2-C\le f(x)\le C(1+d_g(p,x)^2),\\
 \int_X (1+f)^k e^{-\epsilon f}\,\dvol_g<\infty
       \qquad(\epsilon>0,\ k\ge0).
 \end{gathered}
\end{equation}
By \eqref{norm}, $|\nabla f|^2\le 2f$. Both $\nabla f$ and
$J\nabla f$ have at most linear growth and are complete.

Every holomorphic isometry preserves $f$ by the uniqueness of the
normalized potential in Section~\ref{conventions}. The holomorphic
isometry group $K$ is a closed Lie subgroup of the isometry group
of the complete orbifold and acts properly on $X$. The orbit map
$K\to X$, $\sigma\mapsto\sigma(p)$, is therefore proper. Its
image lies in the compact minimum set of $f$, so $K$ is compact.
Every element of $K$ preserves $J\nabla f$. Since $f$ is
nonconstant, the closure of the flow of $J\nabla f$ is a
nontrivial central torus in $K^0$ and lies in every maximal
torus of $K^0$.

\begin{lemma}[Canonical Hamiltonians]\label{canonical}
Let $T\subset K^0$ be a torus containing the flow of $J\nabla f$,
and let $b\in\mathfrak t=\operatorname{Lie}(T)$ generate this flow.
Identify $Y\in\mathfrak t$ with its vector field and put
$V=(-JY)^{1,0}$ and $d\mu=e^{-f}\dvol_g$. Then
\begin{equation}\label{ham}
 h_Y=-\Div_\mu V,\qquad dh_Y=-\iota_Y\omega,\qquad
 \Delta_f h_Y=-2h_Y .
\end{equation}
The $h_Y$ are real and $T$-invariant. They define a proper moment
map $\Phi\colon X\to\mathfrak t^*$ by
$\langle\Phi,Y\rangle=h_Y$, with $h_b=f-2$. At a zero of $Y$,
$h_Y$ is minus the sum of the infinitesimal complex weights.
\end{lemma}

\begin{proof}
Extend divergence complex linearly. In a uniformizing chart write
$d\mu=e^{-H}dV$ for constant coordinate volume $dV$. Up to a
constant, $H=f-\log\det(g_{i\bar j})$, so $H_{i\bar j}=g_{i\bar j}$.
Since $V$ is holomorphic,
\[
 h_Y=VH-\partial_i V^i,\qquad
 \partial_{\bar j}h_Y=g_{i\bar j}V^i.
\]
The field $Y=\mathrm i(V-\bar V)$ preserves $\mu$, whence $h_Y$
is real and $\nabla h_Y=V+\bar V=-JY$. Taking weighted divergence
gives $\Delta_f h_Y=-2h_Y$. For $Y=b$, the gradients of $h_b$ and
$f$ agree, and \eqref{norm} fixes the difference to be $-2$.
Properness of this component implies properness of $\Phi$.
The Hamiltonians are invariant since $T$ is abelian and preserves
both $J$ and $\mu$.

At a zero of $Y$, take a unitary eigenbasis in the uniformizer
in which the linear part of $V$ is $\sum_i w_i z_i\partial_{z_i}$.
The divergence formula gives $h_Y=-\sum_i w_i$ there. For a
generator of period $2\pi$ the $w_i$ may be rational, since a
full turn can lift to a nontrivial deck transformation.
\end{proof}

Invariance of the Hamiltonians makes the principal $T$-orbits
isotropic. The principal stabilizer is trivial since it fixes a
dense open set by commutativity and the action is effective.
Consequently $1\le\dim T\le2$. From now on take $T$ maximal.

\subsection{Volume minimization}
Write $P=\Phi(X)$ and consider the recession cone
$C_P=\{v:P+\R_{\ge0}v\subset P\}$. Define
\[
 \Lambda_P=\{\xi\in\mathfrak t:\langle v,\xi\rangle>0
                  \text{ for every }v\in C_P\setminus\{0\}\},
 \qquad
 \nu=\Phi_*\!\left(\frac{\omega^2}{2(2\pi)^2}\right).
\]
We use angular coordinates of period $2\pi$. A cone is
\emph{pointed} if it contains no line through the origin.

\begin{proposition}[Weighted volume principle]\label{volume}
The fibers of $\Phi$ are connected. Its image $P$ is closed,
convex and locally polyhedral, with $0\in P^\circ$ and
$b\in\Lambda_P$. The function
\begin{equation}\label{volumedisplay}
 \mathcal V(\xi)=\int_P e^{-\langle y,\xi\rangle}\,d\nu(y),
 \qquad \xi\in\Lambda_P ,
\end{equation}
is finite, smooth and strictly convex. Its unique minimizer is $b$,
characterized by
\begin{equation}\label{balance}
                \int_P y\,e^{-\langle y,b\rangle}\,d\nu(y)=0 .
\end{equation}
\end{proposition}

\begin{proof}
The convexity theorem for proper moment maps on Hamiltonian
orbifolds \cite[Theorem~1.1]{LMTW} gives connected fibers and a
closed, convex, locally polyhedral image. At a principal point
the infinitesimal action is injective, so $d\Phi$ is surjective
and $P$ has full dimension. The sublevel sets of
$\langle y,b\rangle$ on $P$ are images under $\Phi$ of compact
sublevel sets of $f$. Thus $\langle v,b\rangle>0$ for every
nonzero $v\in C_P$, and $C_P$ is pointed.

For $\xi\in\Lambda_P$ there exist $\delta>0$ and $C>0$ such that
\begin{equation}\label{recession}
           \langle y,\xi\rangle\ge\delta |y|-C\qquad(y\in P).
\end{equation}
Indeed, let $|y_j|\to\infty$ with $y_j\in P$ and
$y_j/|y_j|\to v$. For $y\in P$ and $t\ge0$ the points
$y+(t/|y_j|)(y_j-y)$ lie in $P$ for all large $j$. Passing to the
limit gives $y+tv\in P$. Compactness of the set of unit recession
directions now gives \eqref{recession} locally uniformly in $\xi$.
In particular,
\[
 |\Phi|\le C(1+f),\qquad f\le 2+|b|\,|\Phi|.
\]
Together with \eqref{growth}, these estimates justify
differentiation under the integral to all orders. The Hessian
in a direction $\eta$ is
\[
 D^2\mathcal V(\xi)[\eta,\eta]
  =\int_P\langle y,\eta\rangle^2e^{-\langle y,\xi\rangle}\,d\nu(y).
\]
Every relatively open nonempty subset of $P$ has nonempty open
preimage, so $\operatorname{supp}\nu=P$. Full dimension yields
strict positivity for $\eta\ne0$.

Choose $\chi\in C_c^\infty([0,\infty))$ equal to one on $[0,1]$
and zero on $[2,\infty)$. Set $\chi_L=\chi(f/L)$ for $L\ge1$.
Equation~\eqref{norm} gives
\[
 \Delta_f\chi_L
 =L^{-1}\chi'(f/L)(4-2f)+L^{-2}\chi''(f/L)|\nabla f|^2 .
\]
This expression is uniformly bounded and supported where
$L\le f\le2L$. Since $h_Y\in L^1(\mu)$, weighted integration by
parts in \eqref{ham} gives
\[
 -2\int_X \chi_L h_Y\,d\mu
     =\int_X h_Y\Delta_f\chi_L\,d\mu\longrightarrow0 .
\]
Thus $\int_X\Phi\,d\mu=0$. As $f=2+\langle\Phi,b\rangle$, this is
\eqref{balance}, and strict convexity proves the minimization
claim. If $0\notin P^\circ$, separation gives a nonzero linear
functional nonnegative on $P$. It is positive on a nonempty open
subset, contradicting \eqref{balance}.
\end{proof}

The cone $\Lambda_P$ provides proper Hamiltonians for circle
actions even when the soliton flow is not periodic. We now use
these circles to construct a projective completion.

\section{Compactification and the polarized Fano fibration}\label{completion}

Let $T$ be a maximal torus as in Section~\ref{basic}. Write
$N=\{Y\in\mathfrak t:\exp(2\pi Y)=1\}$ for the integral lattice.
For any primitive $Y\in N\cap\Lambda_P$ put
\[
                  h=h_Y=\langle\Phi,Y\rangle .
\]
The function $h$ is proper and bounded below by \eqref{recession}
and properness of $\Phi$. Since $X$ is connected and noncompact
and $0\in P^\circ$, its image is $[t_0,\infty)$ for some
$t_0<0$. Applied to this circle, the convexity theorem
\cite[Theorem~1.1]{LMTW} gives connected levels. At this stage
we use only the compact circle action. In particular, we have
not assumed completeness of $-JY$ or proportionality of $Y$ and $b$.

\subsection{Fixed components and stabilizers}

\begin{lemma}\label{finiteness}
The fixed locus consists of a connected minimum component and
finitely many isolated saddles. In particular, $X_{\sing}$ is finite.
\end{lemma}

\begin{proof}
Every singular point is fixed since $X_{\sing}$ is discrete.
At a fixed point $p$, the local lifts of the circle form a compact
extension of $S^1$ by the finite chart group $\Gamma_p$. Averaging
holomorphic coordinates linearizes this extension. The lifted
one-parameter group commutes with $\Gamma_p$, and its time-$2\pi$
map belongs to $\Gamma_p$. This accounts for the possible rational
weights. Along a fixed curve the time-$2\pi$ map fixes the tangent
line pointwise and hence is the identity, since $\Gamma_p$ acts
freely off the origin. The normal weight is then $\pm1$ by
effectivity.

In equivariant Darboux coordinates $h$ is Morse--Bott, with normal
Hessian of the signs prescribed by the weights. In particular, a
fixed component of local extrema is open and closed in its level.
Connectedness of the level implies that it coincides with this
component. Properness puts the value at an endpoint of the image.
Indeed, a sequence approaching the value from the excluded side
would have a subsequence converging to the component. Thus the only
extremal component is $h^{-1}(t_0)$, and every other component is
an isolated saddle. Local linearization also shows that each compact
sublevel meets only finitely many fixed components.

At a saddle $p_j$ the two weight lines are distinct. The group
$\Gamma_{p_j}$ preserves both lines and acts faithfully on each,
so it is cyclic of order $m_j$, possibly $1$. Write the weights
as $-a_j/m_j$ and $b_j/m_j$, where $a_j,b_j$ are positive integers.
Lemma~\ref{canonical} gives
\begin{equation}\label{saddle}
 t_j=h(p_j)=(a_j-b_j)/m_j.
\end{equation}
On each punctured axis the $m_j$-th power of the corresponding
coordinate is a coordinate downstairs. The stabilizer orders on
the negative and positive axes are therefore $a_j$ and $b_j$,
respectively. Away from both axes the action is free. Indeed, a
lift fixing a point modulo $\Gamma_{p_j}$ would agree with a deck
transformation on both weight lines. It would then induce the
identity on an open set and hence on $X$.

For a regular value $t>t_0$, define
\[
 E(t)=\sum_{\mathcal O\subset h^{-1}(t)}
       \bigl(|\operatorname{Stab}(x_{\mathcal O})|-1\bigr),
 \qquad x_{\mathcal O}\in\mathcal O,
\]
where the sum ranges over the exceptional circle orbits.
The level is smooth, and each finite stabilizer acts by rotations
on a transverse disk in the level. This action is faithful since
the stabilizer already fixes the orbit and gradient directions.
The slice theorem thus makes the exceptional orbits isolated in
the orbit space, with no accumulation at any orbit. Compactness
gives $E(t)<\infty$.

Equivariant transport makes $E$ constant on a regular interval.
For a critical value $\tau>t_0$, remove small disjoint invariant
Darboux balls about its saddles. Their boundaries are transverse to
the levels near $\tau$ by the indefinite quadratic model. On the
remaining compact band, an invariant lift of $\partial_t$ tangent
to these boundaries identifies the levels equivariantly. Inside a
ball the negative axis gives one orbit just below $\tau$, and the
positive axis gives one just above. Consequently
\[
 E(\tau+)-E(\tau-)
   =\sum_{t_j=\tau}(b_j-a_j)
   =-\tau\sum_{t_j=\tau}m_j.
\]
For $\tau>0$ each summand $b_j-a_j$ is a strictly negative integer.
Fix a positive regular value $t_*$. On any compact band above $t_*$
the total number of saddles between $t_*$ and the upper regular
endpoint is at most $E(t_*)$, since $E$ is nonnegative. Letting the
upper endpoint tend to infinity proves finiteness. The fixed locus
is now compact, as is its closed discrete subset $X_{\sing}$.
\end{proof}

\begin{lemma}[Completeness of the complexified action]\label{complexify}
The critical set of $f$ is compact. The action of $T$ extends
to an effective holomorphic action of its complexification
$T_{\C}$ on $X$.
\end{lemma}

\begin{proof}
Let $T_b$ be the closure of the flow generated by $b$. Its Lie
algebra $\mathfrak t_b$ is a rational subspace of $\mathfrak t$.
Since $\Lambda_P$ is an open cone containing $b$, its intersection
with $\mathfrak t_b$ contains a primitive lattice vector $Y_0$.
For this choice we have
\[
      \Crit f=X^{T_b}\subset X^{S^1_{Y_0}}=\Crit h_{Y_0}.
\]
Lemma~\ref{finiteness} makes the right side compact, and the left
side is closed. The choice of $Y_0$ inside $\mathfrak t_b$ matters
when $T_b$ is a proper subtorus of $T$.

For every $V\in\mathfrak t$, the field $JV$ commutes with
$\nabla f$ because the action preserves $J,g$ and $f$.
Take a compact sublevel $L$ of $f$ containing $\Crit f$ in its
interior. Every negative gradient trajectory enters $L$ in
finite time. Until it does, it stays in a compact slab on which
$|\nabla f|$ has a positive lower bound. The local flow of $JV$
exists for a common time interval about zero on $L$. Pulling
this local flow back by the complete negative gradient flow
gives the same existence interval at every point of $X$.
Consequently $JV$ is complete. The fields $JV$ commute with one
another by integrability of $J$ and holomorphicity of the
commuting fields in $\mathfrak t$. Their flows and the original
torus action give the asserted holomorphic action.

To see effectivity, write an element of $T_\C$ as a compact torus
element times the time-one flow of $-JV$ for $V\in\mathfrak t$.
If $V\ne0$, that flow strictly increases $h_V$ at a principal
point, since $-JV=\nabla h_V$. The compact element preserves
$h_V$, so the product cannot act trivially. The compact action
itself is effective.
\end{proof}

\subsection{The cut and its polarization}

Fix again any primitive $Y\in N\cap\Lambda_P$. Denote the
complexified circle by $a\colon\Cs\times X\to X$, so that
$a_{e^s}$ is the time-$s$ flow of $\nabla h$. We keep $Y$
fixed throughout the construction.

\begin{proposition}\label{cutprop}
For all $A$ above the critical values of $h$, cutting at $A$
gives the same $T$-equivariant complex completion $Z=X\sqcup D$.
The surface $Z$ is projective with quotient singularities, and
the action of $T_\C$ extends algebraically to $Z$. The connected
curve $D$ is fixed pointwise by $a(\Cs)$ with normal weight $-1$.
The reduced form $\omega_A$ satisfies
\begin{equation}\label{cutclass}
 [\omega_A]/(2\pi)=-K_Z+(A-1)D.
\end{equation}
For rational $A$ in this range the divisor on the right is ample.
Moreover, $D$ is nef and semiample.
\end{proposition}

\begin{proof}
Let $U=\Cs\cdot h^{-1}(A)$. Along each nonconstant real orbit the
derivative of $h$ is $|\nabla h|^2$. Any finite limit of $h$ in
either time direction is a critical value, by properness and the
positive lower bound for $|\nabla h|$ on compact regular bands.
The backward limit is always finite. It follows that $U$ consists
precisely of the points escaping every compact subset of $X$ under
forward dilation. The flow identifies $U$ with
$\R\times h^{-1}(A)$, so the $\Cs$-action there is proper and
locally free.

Equip $M=X\times\C$ with the product form
$\omega+\tfrac{\mathrm i}{2}dz\wedge d\bar z$ and the diagonal
action $\lambda(x,z)=(a_\lambda x,\lambda z)$. For the level
$L_A=\{h(x)+|z|^2/2=A\}$ the saturation is
\[
 \Omega=(X\times\Cs)\cup(U\times\C).
\]
Indeed, along diagonal dilations the moment increases strictly on
$\Omega$, its backward limit is below $A$, and its forward limit
is infinite. Every real orbit in $\Omega$ therefore meets $L_A$
once and transversely. The level is compact by properness and the
lower bound for $h$. Its K\"ahler quotient $L_A/S^1$ identifies
with the holomorphic orbifold quotient $Z=\Omega/\Cs$. The common
orthogonal complement of the circle and dilation directions maps
complex linearly to the quotient tangent space, giving the reduced
form $\omega_A$.

The slice $z=1$ identifies the open part with $X$, and $z=0$
gives $D=U/\Cs\simeq h^{-1}(A)/S^1$, which is connected.
A transverse holomorphic disk in $U$ can be chosen invariant
under the finite stabilizer of its center. Properness and the
inverse function theorem give a slice after shrinking the disk.
Near $D$ the quotient chart is the product of this disk with the
$z$-line modulo the stabilizer. It acts faithfully on the disk
by effectivity and on the line by the diagonal action. Thus the
new quotient singularities are isolated. The residual action
satisfies $[a_\lambda x,z]=[x,\lambda^{-1}z]$, so $D$ is fixed
pointwise with normal weight $-1$. Both $\Omega$ and this quotient
description are independent of $A$.

To compute the class, write
\[
 V=(-JY)^{1,0},\qquad \Xi=V+z\partial_z,\qquad
 H=f-\log\det(g_{i\bar j}),\qquad \widehat H=H+|z|^2/2.
\]
The anticanonical weight $\widehat H$ on $M$ has curvature the
product form. The divergence identity \eqref{ham} gives
\[
 \Xi\widehat H-\partial_\alpha\Xi^\alpha=h+|z|^2/2-1.
\]
The shift by $-1$ comes from the tangent representation on the
extra complex line. For rational $A$ choose $m\in\Z_{>0}$ with
$k=m(A-1)\in\Z$. Twist the natural lift to $(-K_M)^{\otimes m}$
by the character $\lambda\mapsto\lambda^k$. Along the diagonal
circle the covariant derivative of an equivariant section in the
coordinate frame is multiplication by
\[
 \mathrm i\bigl(m\partial_\alpha\Xi^\alpha+k-m\Xi\widehat H\bigr).
\]
This vanishes on $L_A$. The invariant connection thus descends
with curvature $m\omega_A$, and its $(0,1)$-part agrees with the
quotient holomorphic structure by evaluation on horizontal lifts.

The vector field $\Xi$ equivariantly trivializes the vertical
holomorphic tangent line on $\Omega$. Taking determinants in the
tangent sequence shows that the untwisted anticanonical bundle
descends to $-K_Z$. The character of weight one gives
$\mathcal O_Z(D)$, since $z$ is an equivariant section vanishing
simply on the preimage of $D$. The descended orbifold line bundle
is therefore $\mathcal O_Z(-mK_Z+kD)$. This proves \eqref{cutclass}
for rational $A$. Under the fixed identification with $\Omega/\Cs$
the intersection point of each real orbit with $L_A$ depends
smoothly on $A$ by transversality. Hence the reduced form varies
smoothly, and the identity extends to all $A$ in the stated range.

For rational $A$ take a sufficiently divisible power so that each
local group acts trivially on the fiber over its fixed point.
Orbifold Kodaira embedding \cite{Baily} then gives projectivity
and ampleness on the coarse surface. The $T$-action on the
$X$-factor preserves the level and commutes with the diagonal
action. It thus acts holomorphically on $Z$ and preserves $D$.
A very ample multiple of $-K_Z+(A-1)D$ carries the natural
linearization induced by the canonical bundle and the invariant
divisor. Diagonalizing $T$ on its sections extends the action
to an algebraic action of $T_\C$ on the ambient projective space.
Both $Z$ and $D$ are algebraic there by Chow's theorem and are
preserved by Zariski density of $T$ in $T_\C$. On $X$ the
extension agrees with Lemma~\ref{complexify} by holomorphicity.

Dividing \eqref{cutclass} by $A$ and passing to the limit shows
that $D$ is nef. Since $Z$ is klt and $nD-K_Z$ is ample for
$n\gg1$, the base point free theorem \cite[Theorem~3.3]{KM}
applies to a Cartier multiple of $D$.
\end{proof}

\subsection{Reduced areas and rationality}\label{reducedareas}

Set
\[
 \chi=-(K_Z+D)\cdot D,\qquad d=D^2,\qquad
 \kappa_j=\frac{m_j}{a_jb_j}.
\]
The intersection numbers determine the density on the last regular
interval. Each saddle contributes a change of slope when we pass
to the next interval below it. Accordingly, for $t>t_0$ define
\begin{equation}\label{dh}
 A(t)=\chi+dt-\sum_j\kappa_j(t_j-t)_+,\qquad x_+=\max\{x,0\},
\end{equation}
and take $A(t)=0$ for $t<t_0$. The following formula incorporates
the local orbifold factors in the weighted volume calculation
of \cite[Appendix~A]{CDS}. To distinguish the chosen ray from
the full cone of parameters, write
$\mathcal V_Y(z)=\mathcal V(zY)$ for $z>0$.

\begin{lemma}\label{speed}
The pushforward of $\omega^2/(2(2\pi)^2)$ by $h$ is $A(t)\,dt$,
with $A(t)>0$ for $t>t_0$. We have $\chi>0$, the coarse curve
of $D$ is $\PP^1$, and $Z$ is rational. For $A_0=A(t_0+)$ and
$s_0=d+\sum_j\kappa_j$, the weighted volume is
\begin{equation}\label{localization}
 \mathcal V_Y(z)=e^{-zt_0}\left(\frac{A_0}{z}+\frac{s_0}{z^2}\right)
              -\sum_j\frac{\kappa_j e^{-zt_j}}{z^2},\qquad z>0 .
\end{equation}
\end{lemma}

\begin{proof}
On a regular interval use equivariant transport to identify the
levels and choose an invariant connection $\vartheta$ with
$\vartheta(Y)=1$. Since $\iota_Y\omega=-dh$, the closed form
$\omega-d(h\vartheta)$ is basic. It descends to the product of
a reduced curve with the interval, and the cohomology class of
its restriction to the curve is constant. Thus the reduced
symplectic class varies affinely with the level. Integration along
the circle gives the density as the orbifold area of the reduced
curve divided by $2\pi$. Above the last critical value this equals
$\chi+dt$, by restricting \eqref{cutclass} at $A=t$ to $D$.

At a saddle $p_j$, take equivariant Darboux coordinates upstairs
and let $x,y$ denote half the squared moduli. Integrating out the
angles and dividing by the chart order gives the pushforward of
$dx\,dy/m_j$ on the positive quadrant under
\[
 (x,y)\longmapsto t_j+(-a_jx+b_jy)/m_j.
\]
Insert a smooth compactly supported cutoff $\rho(x,y)$ equal to
one near the origin in the chart. Integration in $y$ gives the
local density
\[
 \frac1{b_j}\int_{m_j(t_j-t)_+/a_j}^{\infty}
 \rho\left(x,\frac{m_j(t-t_j)+a_jx}{b_j}\right)\,dx.
\]
Extend $\rho$ smoothly to the plane, keeping it equal to one
near zero. Replacing the lower limit by zero gives a smooth
function of $t$. The integral removed from this smooth function
is exactly $\kappa_j(t_j-t)_+$ near $t_j$. The contribution away
from all saddles at the level is smooth by the submersion theorem
and properness. Thus, after adding
$\sum_{t_j=\tau}\kappa_j(\tau-t)_+$ to the density near $\tau$,
the affine pieces agree in value and slope at $\tau$. Descending
through the critical values gives \eqref{dh}.
Each critical level has measure zero, since its regular part is a
hypersurface and its fixed components have real dimension at most
two. There are no atoms.

Every interior level contains a regular point, even at a critical
value by the saddle model. A small neighborhood of such a point
contributes a positive smooth density near the value. By continuity
$A(t)>0$ for $t>t_0$, and in particular
$\chi=A(0)+\sum_j\kappa_j(t_j)_+>0$. Orbifold adjunction gives
\[
 \chi=2-2g(D)-\sum_{q\in D\cap Z_{\sing}}(1-1/m_q),
\]
where $g(D)$ is the genus of the coarse curve and $m_q$ the chart
order at $q$. Indeed, the chart group acts faithfully on the tangent
line of $D$, so the orbifold canonical degree includes exactly the
indicated corrections. It follows that $D_{\rm coarse}\simeq\PP^1$.

In an equivariant projective embedding, taking the limit as
$\lambda\to\infty$ amounts on a dense open set to projection to
the highest occurring weight space. By the line charts of the cut
this defines a dominant rational map $Z\dashrightarrow D$ whose
general fibers in $U$ are single $\Cs$-orbits. The differences of
the weights of the generically nonzero homogeneous coordinates
have greatest common divisor one, since otherwise a nontrivial
root of unity would act trivially on $Z$. A Laurent monomial in
their ratios therefore gives a rational function of weight one.
On a general orbit this function is a coordinate in $\Cs$.
Together with the limit map it gives a birational map
$Z\dashrightarrow D\times\PP^1$, proving rationality.

Finally, for $t>t_0$ rewrite \eqref{dh} as
\[
 A(t)=A_0+s_0(t-t_0)-\sum_j\kappa_j(t-t_j)_+.
\]
Taking the Laplace transform gives \eqref{localization}.
\end{proof}

\begin{remark}\label{raywarning}
The full weighted volume has its minimum at $b$. The minimum
of the restriction $\mathcal V_Y$ determines the soliton vector
only when $b$ lies on the ray $\R_{>0}Y$. The construction of
$Z$ and the proof of rationality hold for every primitive
$Y\in N\cap\Lambda_P$.
\end{remark}

\subsection{The affinization and its polarization}\label{fibration}

We recall the terminology of \cite[Definitions~2.1, 2.2 and~2.3]{SunZ}
and \cite[Definition~7.1]{HZ}. A \emph{Fano fibration} is a
projective surjection $\pi\colon X\to B$ between normal varieties
with $\pi_*\mathcal O_X=\mathcal O_B$, $X$ klt and $-K_X$
relatively $\mathbb Q$-ample. A polarization consists of an
equivariant torus action and an element $b$ of the compact torus
Lie algebra. The base must be affine with a unique torus fixed
point and $b$ must pair positively with every nonzero weight
occurring in its coordinate ring. We use the convention
\[
 u\bigl(\exp(tV)x\bigr)=e^{\mathrm i t\langle\alpha,V\rangle}u(x)
 \qquad (u\in R_\alpha,\ V\in\mathfrak t),
\]
where $R_\alpha$ is the weight space of functions of weight
$\alpha$. The action on the base can have a kernel.

\begin{proof}[Construction of the fibration in Theorem~\ref{algebraicity}]
Proposition~\ref{cutprop} and Lemma~\ref{speed} give a normal
rational projective surface $Z$ with quotient singularities and
a connected smooth orbifold curve $D$ with coarse space $\PP^1$.
In particular, $D$ is irreducible and the analytic identification
$X\simeq Z\setminus D$ endows $X$ with a quasi-projective algebraic
structure. Since $D$ has empty support on $X$,
\[
               (-K_Z+nD)|_X=-K_X .
\]
Restriction of a sufficiently divisible ample Cartier multiple
shows that $-K_X$ is $\mathbb Q$-ample.

\smallskip
\noindent\emph{The morphism defined by the boundary.}
Choose $m>0$ such that $mD$ is Cartier and base point free.
Take the Stein factorization of its complete linear system,
\[
 Z\xrightarrow{\,q\,}\overline B
   \xrightarrow{\,j\,}\Phi_{|mD|}(Z)\subset\PP^L .
\]
Here $\overline B$ is normal and projective, $q$ has connected
fibers with $q_*\mathcal O_Z=\mathcal O_{\overline B}$, and $j$
is finite. Let $H$ be the pullback by $j$ of the hyperplane
section defined by the canonical section of $\mathcal O_Z(mD)$.
It is an effective ample Cartier divisor and
\begin{equation}\label{boundaryfiber}
                     q^*H=mD
\end{equation}
as divisors. In particular, $B=\overline B\setminus\operatorname{Supp} H$
is affine and $q^{-1}(B)=X$. Restriction gives a projective
surjection $\pi\colon X\to B$ with
$\pi_*\mathcal O_X=\mathcal O_B$. It follows that
\[
 R:=\Gamma_{\mathrm{alg}}(X,\mathcal O_X)
   =\Gamma(B,\mathcal O_B),\qquad B=\operatorname{Spec}R=B_X .
\]
In particular $R$ is finitely generated. Since $X$ has quotient
singularities and $-K_X$ is $\mathbb Q$-ample, $\pi$ is a Fano
fibration. The $T_\C$-linearization of $\mathcal O_Z(mD)$
preserving the canonical section makes the Stein factorization
equivariant, and $\operatorname{Supp}H=q(D)$ is invariant.

\smallskip
\noindent\emph{The soliton direction.}
Let $\varphi_s$ be the complete flow of $\nabla f=-Jb_X$, where
$b_X=J\nabla f$. For $u\in R_\alpha$, holomorphicity gives
\begin{equation}\label{flowweights}
              u(\varphi_s x)=e^{s\langle\alpha,b\rangle}u(x).
\end{equation}
For $s\le0$ the orbit stays in the compact sublevel
$\{f\le f(x)\}$. Thus $\langle\alpha,b\rangle\ge0$ whenever
$R_\alpha\ne0$.

If the pairing is zero, $u$ is constant along each such orbit.
The integral
\[
 \int_{-\infty}^0|\nabla f|^2(\varphi_s x)\,ds
       =f(x)-\lim_{s\to-\infty} f(\varphi_s x)
\]
is finite. A sequence of times tending to $-\infty$ therefore
gives a subsequence converging to a point of $\Crit f$.
By Lemma~\ref{complexify}, $\Crit f=X^{T_b}$ is compact.
Local holomorphic linearization shows that it has finitely many
connected complex components. Every holomorphic function on
each of these components is constant. Thus $u(X)$ is finite,
and connectedness of $X$ makes $u$ constant. We conclude that
\[
 R_0=\C,\qquad \langle\alpha,b\rangle>0
       \quad\text{if }\alpha\ne0\text{ and }R_\alpha\ne0.
\]
The sum of the nonzero weight spaces is an ideal with quotient
$\C$. It defines a fixed point $o$, and every fixed point must
annihilate all nonzero weight spaces. This proves uniqueness of
$o$ and the polarization assertion.

\smallskip
\noindent\emph{The dimension of the base.}
The morphism $q$ is nonconstant because $mD$ is nonzero,
effective and base point free. By \eqref{boundaryfiber} and
ampleness of $H$, the base has dimension two precisely when
$D^2>0$. In that case $q$ is generically finite and
$q_*\mathcal O_Z=\mathcal O_{\overline B}$ identifies the
function fields at the generic point. Thus $\pi$ is birational.
For a proper birational morphism of normal surfaces the locus
in the target with positive-dimensional fiber is finite. Indeed,
a curve of such fibers would have inverse image of dimension at
least two, contradicting dominance and irreducibility. Off this
finite set the morphism is finite and birational, hence an
isomorphism by normality. The set is $T$-invariant, so each of its
points is fixed and it is contained in $\{o\}$.

If $D^2=0$, the normal projective curve $\overline B$ is rational
because it is dominated by the rational surface $Z$. For example,
restrict a dominant rational map $\PP^2\dashrightarrow\overline B$
to a general line and apply L\"uroth's theorem. Hence
$\overline B\simeq\PP^1$. Since $\operatorname{Supp}H=q(D)$ is
irreducible, it is a single point, say $\infty$, and
$B_X\simeq\mathbb A^1$. A general fiber $F$ avoids the finitely
many singular points of $Z$ and is smooth and connected by
generic smoothness and Stein factorization. We have
$F^2=D\cdot F=0$, so ampleness of $-K_Z+nD$ and adjunction give
\[
             2g(F)-2=(K_Z+F)\cdot F=K_Z\cdot F<0 .
\]
Thus $F\simeq\PP^1$. The image of the nonsmooth locus of $\pi$
is closed by properness and is a finite invariant subset of the
base. It is contained in $\{o\}$. The same adjunction calculation
applies to every smooth fiber over $B_X\setminus\{o\}$.
Proposition~\ref{finitefunctions} identifies the coordinate ring
intrinsically, and Proposition~\ref{simpleconnected} below proves
simple connectedness.
\end{proof}

\begin{corollary}[Multiplicity at infinity]\label{multiplicity}
If $D^2=0$, write $q^*(\infty)=\ell D$ with $\ell$ a positive
integer. Then
\[
                  \chi=\frac{2}{\ell},\qquad
                  A(t)=\frac{2}{\ell}\quad(t\gg1).
\]
For an affine coordinate $s$ on $B_X$ vanishing at $o$ the
cutting circle acts by $s(a_\lambda x)=\lambda^\ell s(x)$,
where we identify $s$ with its pullback to $X$.
\end{corollary}

\begin{proof}
By \eqref{boundaryfiber} the fiber over $\infty$ is supported
on $D$. At a general point of $D$ its multiplicity is the
vanishing order of a local parameter of the base, giving
$\ell\in\Z_{>0}$. Since $\ell D$ is linearly equivalent to a
general fiber, $K_Z\cdot(\ell D)=-2$. Now $D^2=0$ gives the
first identity, and \eqref{dh} gives the second. The base action
fixes $o$ and $\infty$, so $s$ is an eigenfunction. Its pullback
has a pole of order $\ell$ along $D$. The normal weight is $-1$,
so comparison of the leading Laurent coefficients gives the
weight $\ell$.
\end{proof}

For a group $G$ acting on $X$, let $\mathcal O(X)_{G\text{-fin}}$
be the algebra of holomorphic functions whose $G$-translates
span a finite-dimensional complex vector space.

\begin{proposition}[Intrinsic description of the coordinate ring]\label{finitefunctions}
Let $G_b$ be the one-parameter group generated by $J\nabla f$.
For any maximal torus $T\subset K^0$ and any primitive cutting
circle $S^1_Y\subset T$ with $Y\in\Lambda_P$, we have
\[
 \Gamma_{\mathrm{alg}}(X,\mathcal O_X)
  =\mathcal O(X)_{S^1_Y\text{-fin}}
  =\mathcal O(X)_{T\text{-fin}}
  =\mathcal O(X)_{G_b\text{-fin}}.
\]
\end{proposition}

\begin{proof}
Every regular function belongs to a finite-dimensional
$T$-invariant space, since it is pulled back from the affine
$T_\C$-variety $B_X$. Conversely, decompose the span of the
circle translates into characters. For a holomorphic component
$u$ of weight $j\in\Z$, take uniformizing coordinates $(z,v)$
along $D$ in which the circle acts by
$(z,v)\mapsto(z,e^{-\mathrm i\theta}v)$. The Laurent expansion
on the punctured chart has the single term $u(z,v)=g(z)v^{-j}$
with $g$ holomorphic. Thus the pole order is bounded along $D$.
For a sufficiently large divisible $p$, multiplication by the
canonical section of $\mathcal O_Z(pD)$ gives a holomorphic
section of this Cartier line bundle on $Z$. The extension descends
in each finite chart by invariance. Projective GAGA makes the
section algebraic, so $u$ is regular on $X$. This applies to
each character component. Since $T$-finite functions are finite
under $S^1_Y$, the first three algebras agree.

Every $T$-finite function is $G_b$-finite. Conversely, the span
of the translates of a $G_b$-finite function is closed in the
compact-open topology because it is finite dimensional. Continuity
of the action therefore makes the function finite under
$T_b=\overline{G_b}$. Choose $Y_0$ as in Lemma~\ref{complexify},
so that $S^1_{Y_0}\subset T_b$ and $Y_0\in\Lambda_P$. Applying
the first three equalities to the cut for $Y_0$ shows that the
function is $T$-finite. The last algebra depends only on the
soliton flow. Since the morphism to its spectrum is evaluation
of functions, both the base and the map on the complex space
$X$ are independent of the choices.
\end{proof}

\subsection{Simple connectedness of the underlying space}\label{topology}

Keep the cutting circle and its complexification $a$ fixed.
Let $F=h^{-1}(t_0)$ be the minimum component of
Lemma~\ref{finiteness}. We now use the limit as $\lambda\to0$,
opposite to the limit defining the boundary curve $D$.

\begin{proposition}\label{simpleconnected}
The attracting set
\[
 U_-=\{x\in X:\lim_{\lambda\to0}a_\lambda x\in F\}
\]
is Zariski open and dense in $X$. Its underlying space admits
a strong deformation retraction onto $|F|$, which is a point
or a projective line. In particular, $\pi_1(|X|)=1$.
\end{proposition}

\begin{proof}
Use the equivariant projective embedding of
Proposition~\ref{cutprop}. Write the action on points as
\[
 Z\subset\PP\Bigl(\bigoplus_j V_j\Bigr),\qquad
 a_\lambda[v]=\Bigl[\sum_j\lambda^j v_j\Bigr],
 \qquad v_j\in V_j .
\]
Let $j_0$ be the least index for which $v_{j_0}\ne0$ at some
point of $Z$. The set $W=\{[v]\in Z:v_{j_0}\ne0\}$ is a
nonempty Zariski open subset of the irreducible surface $Z$.
The limit map on $W$ is the morphism
\[
 r([v])=\lim_{\lambda\to0}a_\lambda[v]=[v_{j_0}].
\]
Its image is exactly $Z\cap\PP(V_{j_0})$, since the projection
fixes every point of this intersection. In particular the image
is a connected subset of $Z^{\Cs}$.

All normal weights along $F$ are positive. In a linearizing
uniformizer, positive real dilations tending to zero contract
the normal coordinates and preserve the coordinates of weight
zero. Thus a neighborhood of $F$ is attracted to $F$ and meets
$W$ by density. It follows that $r(W)$ meets $F$. As $D$ and
the fixed locus in $X$ are disjoint compact sets, $F$ is a
connected component of $Z^{\Cs}$. Hence $r(W)\subset F$.
Conversely, the connected set $F$ lies in a single projective
weight space, necessarily $\PP(V_{j_0})$. We obtain $r(W)=F$.
The divisor $D$ is fixed pointwise, so $W\cap D=\varnothing$.
The complement of $W$ is closed and invariant and misses $F$,
so no point of this complement can have limit in $F$. Thus
$W=U_-$.

The formula
\[
 H([v],s)=\Bigl[v_{j_0}+\sum_{j>j_0}s^{j-j_0}v_j\Bigr],
                 \qquad 0\le s\le1,
\]
defines a continuous homotopy on $|U_-|$. It is the action of
$s$ for $s>0$, equals $r$ at $s=0$, and fixes $|F|$ throughout.
This gives the asserted strong deformation retraction.

If $F$ is a curve, its coarse space is smooth, since locally it
is a disk modulo a finite group of rotations. The morphism $r$
induces a dominant rational map $Z\dashrightarrow F$. By
Lemma~\ref{speed}, $Z$ is rational. Restricting the resulting
map $\PP^2\dashrightarrow F$ to a general line gives a nonconstant
rational map $\PP^1\dashrightarrow F$. By L\"uroth's theorem
the coarse curve is $\PP^1$. The other possibility is that $F$
is a point. In either case $\pi_1(|U_-|)=1$.

Finally, choose a base point in $U_-\cap X_{\reg}$. The inclusion
$X_{\reg}\hookrightarrow |X|$ induces a surjection on fundamental
groups. Indeed, each of the finitely many singular points has a
contractible cone neighborhood with connected punctured neighborhood
of the homotopy type of $S^3/\Gamma_p$, so this follows from van
Kampen's theorem. In the smooth surface $X_{\reg}$, every stratum
of the algebraic subset $X_{\reg}\setminus U_-$ has real codimension
at least two. By transversality relative to the base point, a
loop in $X_{\reg}$ can be moved off all these strata. Thus
$\pi_1(|U_-|)\to\pi_1(|X|)$ is surjective, proving the claim.
\end{proof}

Together with Section~\ref{compact} and Proposition~\ref{finitefunctions},
this completes the proof of Theorem~\ref{algebraicity}.

\begin{remark}[The two fundamental groups]\label{groups}
For an isolated quotient point $p$, the classifying space of its
orbifold chart has the homotopy type of $B\Gamma_p$, since the
uniformizing ball is equivariantly contractible. The inclusion
of the punctured chart induces an isomorphism on fundamental
groups. Indeed, on classifying spaces this is the map
$S^3/\Gamma_p\to B\Gamma_p$ classifying the universal cover
$S^3\to S^3/\Gamma_p$. Applying van Kampen's theorem first to
the orbifold classifying space and then to the coarse space gives
\[
 \pi_1^{\mathrm{orb}}(X)\simeq\pi_1(X_{\reg}),\qquad
 \pi_1(|X|)\simeq\pi_1(X_{\reg})/N ,
\]
where $N$ is the normal subgroup generated by the images of all
link groups $\pi_1(S^3/\Gamma_p)$ in $\pi_1(X_{\reg})$. Paths
to the chosen base point affect these images only by conjugation.
Thus the local images normally generate $\pi_1(X_{\reg})$ for
the shrinkers of Theorem~\ref{algebraicity}. The maps from the
local groups need not be injective.
\end{remark}

\section{The toric case}\label{toric}

We prove Theorem~\ref{main}\textup{(B)}.
We first describe the moment image of an existing rank-two
shrinker, then construct a shrinker for each polygon.

\begin{corollary}\label{facets}
In rank two, $P$ has finitely many facets. Each has a primitive
integral inward normal $\nu_j$ and supporting equation
$\langle y,\nu_j\rangle=-1$.
\end{corollary}

\begin{proof}
Over the relative interior of a facet the toric local normal form
gives a stabilizer circle fixing a divisor. A general point of that
divisor has trivial orbifold group. The primitive inward generator
has normal weight $1$, since a larger weight would give a nontrivial
finite subgroup acting trivially on a neighborhood. The tangent
weight is zero. Lemma~\ref{canonical} therefore gives the supporting
equation. If $P$ contains a ball of radius $\epsilon$ about zero,
every such normal has length at most $\epsilon^{-1}$. There are
only finitely many possible lattice vectors. Since a closed
full-dimensional locally polyhedral convex set is the intersection
of its facet half-spaces, the claim follows.
\end{proof}

In an integral basis of the torus lattice write
\begin{equation}\label{poly}
 P=\{y\in\R^2:\ell_j(y)=1+\langle\nu_j,y\rangle\ge0,\quad
                        1\le j\le d\},
\end{equation}
with primitive inward normals and no redundant inequalities.
We use the normal fan generated by the \emph{inward} normals.
For a rank-two shrinker the image has this form by
Corollary~\ref{facets}, and it is unbounded since $\Phi$ is
proper and $X$ is noncompact.

For every polygon in part \textup{(B)}, the cone
\[
 C_P=\{v\in\R^2:\langle\nu_j,v\rangle\ge0
                              \text{ for }1\le j\le d\}
\]
is pointed. Indeed, the two normals $\nu_i,\nu_j$ at the specified
vertex are linearly independent. For $v\in C_P\setminus\{0\}$ at
least one of their pairings with $v$ must be positive. In
particular, $\nu_i+\nu_j\in\Lambda_P$.

\subsection{From the moment image to the complex surface}
Start with a rank-two shrinker. By the toric local normal form each
torus orbit is open in its moment fiber, so connectedness makes
each fiber a single orbit. Over the relative interior of a face
the stabilizer Lie algebra is the annihilator of the tangent space
of the face. In particular, fixed points correspond to vertices.
There are finitely many vertices by Corollary~\ref{facets}.
The torus action admits an effective complexification by
Lemma~\ref{complexify}, and the moment map has a proper component
bounded below. By the toric
orbifold correspondence of Li and Zhang
\cite[Definition~2.26 and Theorem~2.34]{LZ}, $X$ is equivariantly
biholomorphic to the toric surface $X_P$ of the normal fan of $P$.
All facet labels are one because the generic isotropy along every
divisor is trivial. At a vertex incident to facets $i,j$, the
local group is
\[
              \Z^2/(\Z\nu_i+\Z\nu_j).
\]
It is cyclic of order $|\det(\nu_i,\nu_j)|$. Indeed, either
primitive vector extends to a lattice basis, and quotienting
first by its span leaves a rank-one lattice. Primitivity of both
vectors also makes the local action free away from the origin,
since a group element fixing either coordinate axis pointwise
would correspond to a nonintegral multiple of a primitive vector
in $\Z^2$. Thus singularity of $X$ is equivalent to the determinant
condition in part \textup{(B)}.

\subsection{Truncation and the affine base}\label{truncation}
The construction in Section~\ref{completion} has a concrete
description in rank two. Choose a primitive $\eta\in N\cap\Lambda_P$
and a rational number $A$ greater than the heights
$\langle y,\eta\rangle$ of all vertices. The polygon
\[
 P_A=P\cap\{y:\langle y,\eta\rangle\le A\}
\]
is bounded by \eqref{recession}. Every old vertex and its normal
cone survive. The cut introduces a single edge with primitive
inward normal $-\eta$. Indeed, $P$ is unbounded in a direction
on which $\eta$ is positive, and the cutting line meets the
interior of $P$ in an interval. The only new cones are the new
ray and the two cones incident to it.

On the cut the moment map of the residual torus is induced by
$(x,z)\mapsto\Phi(x)$ on $L_A$. Its image is $P_A$, since
$|z|^2/2=A-\langle\Phi(x),\eta\rangle$. All labels are one,
including that of the new edge by the slice description in
Proposition~\ref{cutprop}. Hence the compact toric surface is
$Z=X_{P_A}$ and deleting the divisor $D$ of the new ray recovers
the open subfan of $X_P$. Equivalently, writing $D_j$ for the
old invariant divisors on $Z$, the ample $\mathbb Q$-divisor
of the rational polygon is
\[
 \sum_{j=1}^d D_j+AD=-K_Z+(A-1)D,
\]
in agreement with \eqref{cutclass}. Here we use the toric
divisor and polytope correspondence and the canonical divisor
formula \cite[Chapters~4, 6 and~8]{CLS}.

Let $M=\operatorname{Hom}(N,\Z)$ be the character lattice.
A character extends over every ray of the fan of $X_P$ precisely
when its pairings with all $\nu_j$ are nonnegative. Since regular
functions on the dense torus are Laurent polynomials and the
space of regular functions on $X_P$ is torus invariant, we obtain
\begin{equation}\label{toricbase}
  \Gamma_{\mathrm{alg}}(X_P,\mathcal O_{X_P})
      =\C[C_P\cap M],\qquad \dim B_X=\dim C_P .
\end{equation}
In particular, $D^2=0$ precisely when the recession cone is a
ray. A two-dimensional recession cone gives the birational case
of Theorem~\ref{algebraicity}.

\subsection{The equation on the open orbit}
In action--angle coordinates the angular torus has volume
$(2\pi)^2$, so $\nu$ is lattice Lebesgue measure on $P$.
Proposition~\ref{volume} gives
\begin{equation}\label{bary}
 \int_P y\,e^{-\langle b,y\rangle}\,dy=0,\qquad
 f=2+\langle b,y\rangle,\qquad y=\Phi .
\end{equation}
For any polygon of part \textup{(B)}, the first equation determines
a unique $b\in\Lambda_P$. Indeed, \eqref{recession} gives
convergence of the Laplace integral on this cone, and its Hessian
is positive definite. As $|\xi|\to\infty$ the integral diverges
uniformly in direction, by integrating over the half of a ball
about zero on which $\langle y,\xi\rangle\le0$ and restricting
to a smaller ball away from the dividing hyperplane. At any
finite boundary point $\xi_0$ there is a nonzero $v\in C_P$ with
$\langle v,\xi_0\rangle=0$. Translating a small segment transverse
to $v$ inside $P^\circ$ along $\R_{\ge0}v$ gives a half-strip on
which the limiting integral diverges. Fatou's lemma gives
divergence as $\xi\to\xi_0$. Hence the Laplace integral attains
its minimum in $\Lambda_P$.

On the open orbit put $x_i=\log|z_i|^2$ and let $G$ be the
Hermitian matrix of the metric in the coframe $dz_i/z_i$. Set
$\varphi=f-\log\det G-2$. The curvature of the weighted density
gives $D^2\varphi=G$. In the logarithmic frame the fields
$z_i\partial_{z_i}$ have zero coordinate divergence, so
\eqref{ham} gives $D\varphi=\Phi$. Thus
\begin{equation}\label{toricMA}
 \det D^2\varphi=\exp(\langle b,D\varphi\rangle-\varphi),
 \qquad D\varphi(\R^2)=P^\circ .
\end{equation}
The gradient is a diffeomorphism by strict convexity and positive
definiteness of $G$. Changing variables by $y=D\varphi(x)$ gives
\[
 (D\varphi)_*(e^{-\varphi}dx)
       =\mathbf 1_P e^{-\langle b,y\rangle}\,dy .
\]
This measure is finite, centered and full-dimensional. The
moment measure theorem of Cordero-Erausquin and Klartag
\cite[Theorem~2]{CEK} therefore determines the finite convex
function $\varphi$ on $\R^2$ up to translation. Such translations
come from the positive real subgroup of $(\Cs)^2$ and extend to
automorphisms of $X_P$. In particular, $D\varphi(0)=0$ singles
out one representative, since $0\in P^\circ$.

\subsection{Existence and extension across the boundary}
Now start with a polygon $P$ in part \textup{(B)}. It is
full-dimensional, simple and rational, with the presentation
\eqref{poly}, $0\in P^\circ$ and pointed recession cone.
These are the hypotheses of \cite[Assumption~1.1]{CHTX}.
We use the real Monge--Amp\`ere theorem
\cite[Theorem~2.16]{CHTX}, which does not require the adjacent
normals to form a lattice basis. We verify the extension on
finite toric charts below.

The theorem gives a strictly convex symplectic potential $u$
on $P^\circ$ with Guillemin boundary conditions and
\[
 \det D^2u=\exp(\langle y,Du\rangle-u-\langle b,y\rangle),
 \qquad Du(P^\circ)=\R^2 .
\]
Its Legendre transform $\varphi$ satisfies \eqref{toricMA}.
On the open orbit, $\omega=\ddc\varphi$ and $f$ given by
\eqref{bary} satisfy $\rho+\ddc f=\omega$. Moreover,
$(\nabla f)^{1,0}=\sum_i b_i z_i\partial_{z_i}$ is holomorphic
and has divergence $-\langle b,y\rangle$ with respect to
$e^{-f}\dvol_g$. Taking real divergence gives
$\Delta_f f=4-2f$, hence the normalization \eqref{norm}.

\smallskip
\noindent\emph{Vertex charts.}
Relabel the incident normals at a vertex as $\nu_1,\nu_2$ and
put $N=(\nu_1\ \nu_2)$. Pass to the toric chart for the
sublattice $N\Z^2$. In the coordinates $w_i$ associated with
this basis, $x=N(\log|w_i|^2)_i$ on the dense torus, and the
affine facet coordinates are $\ell=\mathbf 1+N^{\mathsf T}y$,
where $\mathbf 1=(1,1)^{\mathsf T}$. The boundary condition is
\[
       u=\ell_1\log\ell_1+\ell_2\log\ell_2+q(\ell),
       \qquad q\ \text{smooth}.
\]
Writing $s_i=|w_i|^2$, the equation $x=Du(y)$ gives
\[
       s_i=\exp(\partial_{\ell_i}u)
             =\ell_i e^{1+\partial_{\ell_i}q}.
\]
The Jacobian of $\ell\mapsto s$ at the vertex is diagonal with
positive entries. Up to the pluriharmonic term from the affine
translation, a potential on the punctured torus chart is
\[
       \sum_i\ell_i\log s_i-u
           =\sum_i\ell_i(1+\partial_{\ell_i}q)-q .
\]
The right side is smooth in $s$ up to the vertex. Its derivatives
in $s_i$ equal $\ell_i/s_i=e^{-1-\partial_{\ell_i}q}$, so the
complex Hessian in $w$ is positive definite at $w=0$. The
potential is invariant under the finite chart group, a subgroup
of the compact torus.

\smallskip
\noindent\emph{Open edges.}
Complete the primitive normal of an edge to an integral basis.
Use the associated affine coordinates $(\ell,t)$ with $\ell=0$
on the edge and write $u=\ell\log\ell+q$. The map
\[
 (\ell,t)\longmapsto
 \bigl(\ell e^{1+q_\ell},q_t\bigr)
\]
is locally invertible along the open edge because the tangential
Hessian $q_{tt}$ is positive there. Its two components are the
squared modulus of the normal coordinate and the logarithm of
the squared modulus of the tangential coordinate. As at a vertex,
the Legendre potential after removing the affine term is smooth.
At $\ell=0$ its complex Hessian has zero mixed term, normal
coefficient $e^{-1-q_\ell}$ and coefficient $1/q_{tt}$ in the
logarithmic tangential coordinate.

These neighborhoods cover the whole boundary orbit. In fact,
for every $A>0$ Legendre duality and continuity up to the boundary
give
\[
 u(y)\ge A|y|-\max_{|x|=A}\varphi(x)\qquad(y\in P).
\]
Thus the restriction to an unbounded edge is superlinear, and
its derivative in the outgoing direction tends to infinity.
At a finite endpoint the logarithmic term for the adjacent facet
gives the corresponding infinite one-sided slope. Consequently
$q_t(0,t)$ ranges over $\R$ on each open edge.

\smallskip
\noindent\emph{Properness and completeness.}
The local extensions agree on overlaps by density of the open
orbit. They extend the moment map and give a local homeomorphism
$X_P/T\to P$, bijective face by face by the preceding range
calculations. Thus it is a homeomorphism, and compactness of $T$
makes the moment map proper. In particular $f$ is proper and
bounded below by \eqref{recession}. The soliton equations extend
by smoothness. For completeness, use the inverse Hessian estimate
of \cite[Proposition~4.4 and the proof of Theorem~1.2 in Section~8]{CHTX},
passed to the limit on compact subsets of $P^\circ$. In our
conventions it gives
\[
 |\nabla f|^2=2b^{\mathsf T}(D^2u)^{-1}b
                \le C\bigl(\langle b,y\rangle+C'\bigr).
\]
The estimate extends by continuity. For sufficiently large $B$,
$\sqrt{B+f}$ is a proper function with bounded gradient.
Every closed metric ball thus lies in a compact sublevel, proving
completeness.

Finally, a biholomorphic isometry carries a maximal torus to a
maximal torus. After conjugation in the identity component of the
holomorphic isometry group, it intertwines the chosen tori up to
a lattice isomorphism. The intrinsic normalization \eqref{ham}
excludes translations of the moment image. Conversely, an
integral linear equivalence of polygons identifies their normal
fans, and uniqueness on the open orbit gives a biholomorphic
isometry. This proves Theorem~\ref{main}\textup{(B)}.

\section{The rank-one action and its algebraic data}\label{cut}

Suppose now that $\operatorname{rank}K^0=1$. There is a unique
primitive generator $Y$ for which $b=cY$ with $c>0$. We use
the completion of Section~\ref{completion} for this circle and
write $a$ for its complexification. Thus
\[
   J\nabla f=cY,\qquad h=h_Y=(f-2)/c,\qquad
   \mathcal V(z)=\mathcal V_Y(z)\quad(z>0),
\]
where we identify the positive ray with $(0,\infty)$.
Proposition~\ref{volume} and Lemma~\ref{speed} identify the
speed $c$ as the unique positive solution of
\begin{equation}\label{speedroot}
                   \int_{t_0}^\infty t A(t)e^{-ct}\,dt=0.
\end{equation}
In particular the fixed-point data and the intersection numbers
in \eqref{dh} determine $c$. To describe the possible completions
we also need a restriction on the automorphisms commuting with
the action.

\subsection{The centralizer of the soliton field}

We use the weighted divergence to associate an eigenfunction to
each commuting holomorphic vector field. Compactness of the critical
locus allows us to prove its square integrability by transporting a
single compact band along the flow. This yields the rank-one
analogue of the Matsushima decomposition in
\cite[Theorem~5.1]{CDS} without a Ricci curvature bound.

\begin{lemma}\label{mat}
Every holomorphic $(1,0)$-field commuting with $W$ is a complex
multiple of $W$. For $d\mu=e^{-f}\dvol_g$, every real
$Y$-invariant weak solution $\alpha\in W^{1,2}(X,\mu)$ of
$-\Delta_f\alpha/2=\alpha$ has holomorphic $(1,0)$-gradient.
The centralizer $\Aut(Z,D)^{\Cs}$ has finitely many components,
with identity component $a(\Cs)$.
\end{lemma}

\begin{proof}
For complex-valued functions set
\[
 Pu=\grad^{1,0}u,\qquad
 Lu=-\Div_\mu(Pu)=-g^{i\bar j}u_{i\bar j}+\bar W u.
\]
On $Y$-invariant functions $L=-\Delta_f/2$. For the weighted
adjoint we have
\begin{equation}\label{matbochner}
 \bar\partial_\mu^*\bar\partial(Pu)=P(Lu)-Pu.
\end{equation}
Indeed, in holomorphic normal coordinates the $i$-th component of
the left hand side is
\[
 -\sum_k u_{k\bar k\bar i}
 +\sum_k f_k u_{\bar k\bar i}
 -\sum_j\Ric_{j\bar i}u_{\bar j}.
\]
In $P(Lu)$ the coefficient $-\Ric_{j\bar i}$ is replaced by
$f_{j\bar i}$, and their difference is determined by \eqref{eq}.

First let $\alpha\in L^2(\mu)$ be a real invariant distributional
solution of $L\alpha=\alpha$. Elliptic regularity on finite charts
gives smoothness. Testing $-\Delta_f\alpha=2\alpha$ against
$\eta^2\alpha$ and absorbing the mixed term yields
\[
 \int_X\eta^2|\nabla\alpha|^2\,d\mu
 \le 4\int_X(\eta^2+|\nabla\eta|^2)\alpha^2\,d\mu.
\]
Here $\eta$ may be any compactly supported Lipschitz cutoff, by
approximation. Distance cutoffs give $P\alpha\in L^2(\mu)$.
Testing \eqref{matbochner} against $\eta^2P\alpha$ gives
\[
 \int_X\eta^2|\bar\partial P\alpha|^2\,d\mu
 \le4\int_X|\bar\partial\eta|^2|P\alpha|^2\,d\mu.
\]
Taking cutoffs tending to one with uniformly vanishing gradients
proves $\bar\partial P\alpha=0$.

Now let $V$ be holomorphic with $[V,W]=0$. As $[V,\bar W]=0$,
the field $V$ commutes with $\nabla f$ and $Y$. The function
\[
 u=-\Div_\mu V=VH-\partial_iV^i
\]
is $Y$-invariant because $Y$ preserves $\mu$. Differentiating in
$\bar z^j$ and using $H_{i\bar j}=g_{i\bar j}$ gives $Pu=V$,
whence $Lu=u$. We verify $u\in L^2(\mu)$.

Let $\varphi_s$ be the flow of $\nabla f$ and choose $B>5$ above
all critical values of $f$. The band
$Q=\varphi_{[0,1]}(\{f=B\})$ is compact, and its translates
$\varphi_\ell(Q)$ for integers $\ell\ge0$ cover $\{f\ge B\}$.
Indeed, every backward trajectory starting above $B$ reaches $B$
in finite time by the positive lower bound for $|\nabla f|$ on
the intervening compact slab. Cover $Q$ by finitely many coordinate
balls relatively compact in larger charts where $f>5$. In each
larger chart write $\varphi_s^*\mu=e^{-H_s}d\lambda$, with
$d\lambda$ Euclidean volume. Holomorphicity of the flow and
\eqref{norm} give
\[
 \ddc H_s=\varphi_s^*\omega,\qquad
 \partial_sH_s=2f\circ\varphi_s-4,\qquad
 \partial_s(f\circ\varphi_s)=|\nabla f|^2\circ\varphi_s
 \le 2f\circ\varphi_s.
\]
Hence $6s-C\le H_s\le Ce^{2s}$ for $s\ge0$ on relatively compact
subcharts. For large $s$, positivity and plurisubharmonicity of
$H_s$ give $\Delta_{\rm Eucl}(H_s^2)\ge2|\nabla_{\rm Eucl}H_s|^2$.
Integrate against a fixed nonnegative cutoff equal to one on the
smaller ball and transfer the Laplacian to the cutoff. The integral
of $|\nabla_{\rm Eucl}H_s|^2$ on the ball is then at most $Ce^{4s}$.
Since $\varphi_s^*V=V$, we obtain
\[
 u\circ\varphi_s=VH_s-\partial_iV^i,\qquad
 \int_{\varphi_s(Q)}|u|^2\,d\mu
 \le Ce^{-6s}(1+e^{4s}).
\]
Summing over integer times proves the claim.

Each real component $v$ of $u$ thus has holomorphic gradient,
so $J\nabla v$ is a holomorphic Killing field. It is complete and
commutes with $Y$. Its flow and the given circle generate a subgroup
with connected compact abelian closure in $K^0$. Rank one forces
$J\nabla v\in\R Y$, and consequently $V=Pu\in\C W$.

Finally, every automorphism of the pair preserves the class of
$-K_Z+nD$. A very ample multiple realizes the centralizer in
$\Aut(Z,D)$ as a closed algebraic subgroup of a projective linear
group. Its Lie algebra injects by restriction into the commuting
fields on $X$. Indeed, a field on $X_{\reg}$ lifts to the punctured
uniformizers and extends by Hartogs' theorem, and the generator of
the complex action is $W/c$. The centralizer therefore has dimension
at most one. Since it contains $a(\Cs)$ and has finitely many
components, its identity component is $a(\Cs)$.
\end{proof}

\subsection{Algebraic data and equivalence}

We now isolate the conditions on the completion that can be
formulated before choosing a metric.

\begin{definition}[Candidate triples for \textup{(C)}]\label{pair}
A \emph{candidate} is a triple $(Z,D,a)$ with the following
properties.
\begin{enumerate}[label=\textup{(\arabic*)},leftmargin=*]
\item $Z$ is a normal rational projective surface with quotient
singularities and an effective algebraic $\Cs$-action $a$.
The complement $X=Z\setminus D$ is singular. The connected divisor
$D$ is fixed pointwise and is a smooth orbifold curve with coarse
space $\PP^1$. In uniformizing charts $D$ is a coordinate axis,
the isotropy acts faithfully on both lines, and the lifted normal
weight is $-1$. Moreover, $\chi=-(K_Z+D)\cdot D>0$.
\item $D$ is nef, and $-K_Z+nD$ is ample for all sufficiently large
integers $n$. The identity component of the centralizer of $a(\Cs)$
in $\Aut(Z,D)$ is $a(\Cs)$.
\item In $X$ exactly one fixed component has all normal weights
positive. The other fixed components are isolated saddles. Let
$t_0$ be minus the sum of the two tangent weights at a point of
the first component, computed in a uniformizer for the primitive
circle of $a$. Define $t_j$ by \eqref{saddle} and $A$ by
\eqref{dh}. Then $t_j>t_0$ for every saddle, and $A(t)>0$ for
$t>t_0$.
\end{enumerate}
Two candidates are equivalent if an isomorphism of the projective
surfaces carries one divisor to the other and intertwines the
actions of every $\lambda\in\Cs$.
\end{definition}

The preceding results give a candidate for every rank-one
shrinker. For an arbitrary candidate we use $\mathcal V(z)$ to
denote the Laplace transform of the prescribed density $A$, without
assuming the existence of a metric. Each candidate determines a
unique positive number $c$ by \eqref{speedroot}. Indeed, $d\ge0$
by nefness, and
the final affine piece is $\chi+dt$ with $\chi>0$. Hence the
Laplace transform diverges as $z\downarrow0$. Since $t_0<0$ and
$A>0$ on $(t_0,0)$, it also diverges as $z\to\infty$. Its second
derivative is strictly positive. The same base point free argument
as in Proposition~\ref{cutprop} shows that $D$ is semiample.

The action on the open surface determines the completion.
To see this, take any candidate. Every orbit has limits at zero
and infinity by projectivity. Near $D$ the circle linearizes
with weights $(0,-1)$ in coordinates $(z,v)$ with $D=\{v=0\}$.
The equivariant changes of coordinates in uniformizers have the
form
\[
 (z,v)\longmapsto(\phi(z),g(z)v)
\]
with $g$ a holomorphic unit, as follows by expanding in powers of
$v$. Thus a neighborhood of $D$ identifies with a disk neighborhood
in its orbifold normal bundle. In this model forward dilation
contracts the normal coordinate. The identification on the
punctured neighborhood therefore extends uniquely to its saturation
by dilating into the neighborhood and then undoing the dilation
in the normal bundle. Applying the same procedure in the opposite
direction gives the inverse.

The saturation is the set $U$ of points escaping compact subsets
of $X$ as $\lambda\to\infty$, since this is exactly the condition
that the forward limit lie in $D$. The negative normal weight also
precludes a backward limit in $D$ for points of $X$. Hence the
quotient of $(X\times\Cs)\cup(U\times\C)$ by the diagonal action
recovers $Z$. On the first open set the identification sends
$[x,w]$ to $a_{w^{-1}}x$, and on the punctured normal bundle it
sends $[(z,v),w]$ to $(z,wv)$. These expressions agree on the
overlap and the latter gives the associated line chart at $w=0$.

An equivariant biholomorphism $F$ of complements preserves escaping
sets. It therefore extends by $[x,w]\mapsto[F(x),w]$, with inverse
induced by $F^{-1}$. The extension is unique by density and
algebraic by projective GAGA. The same quotient description makes
it continuous in $F$ for the compact-open topology, as can be
checked on relatively compact local slices. Thus a connected
compact group commuting with the action extends into the identity
component of the algebraic centralizer. Finally, a biholomorphic
isometry between normalized rank-one shrinkers intertwines the
primitive actions since it preserves $J\nabla f$ and the minimal
positive period of its flow.

The two rank computations give the following conclusions in the
setting of questions~(8) and~(9) of \cite[p.~333]{CDS}.

\begin{corollary}\label{propervolume}
Let $(X,g,f)$ be a noncompact orbifold shrinker surface as in
Theorem~\ref{main}, and let $T$ be a maximal torus of $K^0$.
Then $\Crit f$ is compact, and every sublevel set of the canonical
weighted volume $\mathcal V$ is compact in $\Lambda_P$.
\end{corollary}

\begin{proof}
The critical set is compact by Lemma~\ref{complexify}. In rank
two the ball and half-strip estimates following \eqref{bary}
give compactness of the volume sublevels. In rank one the volume
diverges at both ends of $(0,\infty)$ by \eqref{dh} and the
argument following Definition~\ref{pair}.
\end{proof}

\section{Uniqueness for a prescribed circle action}\label{unique}

Fix a candidate $(Z,D,a)$ as in Definition~\ref{pair}. Write
$X=Z\setminus D$ and let
\[
 Y=\left.\frac{d}{d\theta}\right|_{\theta=0}a_{e^{\mathrm i\theta}},
 \qquad c>0\quad\text{as in \eqref{speedroot}}.
\]
The real dilations $a_{e^u}$ have generator $-JY$. In this
section and the next, invariance refers to the circle generated by $Y$.

\begin{proposition}\label{circleuniq}
Let $(g_j,f_j)$, $j=0,1$, be normalized rank-one shrinkers on $X$
satisfying $J\nabla^{g_j}f_j=cY$. Then
$(g_1,f_1)=a_\lambda^*(g_0,f_0)$ for some $\lambda>0$.
\end{proposition}

We compare a plurisubharmonic envelope on $X$ with weak geodesics
on its compact reduced curves. The energy on each curve is affine
along the geodesic. Integrating the resulting slope inequalities
forces the logarithmic mass of the envelope to be constant when
both endpoints are solitons. We recover the dilation from equality
in a weighted Poincar\'e inequality at just one endpoint. For
comparison with the smooth case, see \cite[Sections~5--6]{EZ}.

\subsection{Anticanonical weights and growth at infinity}
A weight $\psi$ on the orbifold line bundle $-K_X$ determines a
volume density $e^{-\psi}$. In a holomorphic volume frame $\Theta$
this density is $e^{-\psi_\Theta}\Theta\wedge\overline\Theta$.
We suppress the subscript when the frame is understood. Differences
of weights are functions, and the pullback of a weight corresponds
to the pullback of its density. For a smooth invariant weight of
positive curvature put
\[
 \omega_\psi=\ddc\psi,\qquad
 h_\psi=-\Div_{e^{-\psi}}\bigl((-JY)^{1,0}\bigr).
\]
The calculation in \eqref{ham} shows that $h_\psi$ is real and
$dh_\psi=-\iota_Y\omega_\psi$. At any fixed point its value is
minus the sum of the two complex weights of the action.

On a holomorphic slice cover with transverse coordinate $z$ and
orbit coordinate $w$, the action is multiplication in $w$. Use
\[
 r=\log|w|^2,\qquad \Theta=dz\wedge dw/w .
\]
The frame is invariant and $-JY=2\partial_r$. Thus, writing $g_\psi$
for the metric of $\omega_\psi$, we obtain
\begin{equation}\label{uniqrad}
 \psi_r=h_\psi,\qquad
 \psi_{rr}=\tfrac12|\nabla h_\psi|_{g_\psi}^2>0 .
\end{equation}
At infinity we take $w=1/v$, where $v$ is the normal coordinate
of $D$. All estimates on the end are uniform on a finite cover of
$D$ by relatively compact base disks in these charts. We write
$u_1\asymp u_2$ for positive functions whose ratio is bounded above
and below by positive constants for all sufficiently large $r$.

By semiampleness choose $m>0$ such that $mD$ is Cartier and base
point free. Give $\mathcal O(mD)$ the linearization fixing its
canonical section $\sigma^m$. The action on the fibers along $D$
has weight $-m$, so the evaluation of every other weight space
vanishes there. A basis $(s_\ell)$ of the weight $-m$ space
therefore has no common zero on $D$. On $X$ put
\[
 p_\ell=s_\ell/\sigma^m,\qquad
 r_\infty=\frac1m\log\sum_\ell|p_\ell|^2
 \quad\text{where the sum is positive}.
\]
Since $p_\ell(a_\lambda x)=\lambda^m p_\ell(x)$, we have
$\sum_\ell|p_\ell|^2=e^{mr}b(z)$ on each end chart, with $b$
smooth and bounded above and away from zero on the smaller disks.
In particular, $r_\infty$ is smooth and plurisubharmonic near
infinity and $r_\infty-r$ depends only on $z$. The global function
\begin{equation}\label{B}
 B=\left(1+\sum_\ell|p_\ell|^2\right)^{1/(mc)}
\end{equation}
is smooth and plurisubharmonic, since $\log B$ is
plurisubharmonic. It is proper and $B\asymp e^{r/c}$.

Let $\mathcal H$ denote the class of smooth invariant weights of
positive curvature on $-K_X$ satisfying
\begin{equation}\label{trialgrowth}
 \psi\asymp e^{r/c},\qquad
 \psi_r\asymp e^{r/c},\qquad
 0<\psi_{rr}\le C e^{r/c}
\end{equation}
on the end. The constants may depend on the weight. Both $r$ and
the local expression for $\psi$ change by bounded functions of the
base on relatively compact overlaps, so the class is intrinsic.

We first construct a reference weight $\psi_*\in\mathcal H$.
Choose an integer $n$ large enough that $-K_Z+nD$ is ample. A very
ample Cartier multiple, together with the correction in the quotient
charts used in Section~\ref{compact}, gives a smooth positive
orbifold metric on $-K_Z+nD$. Average the weights over the circle.
On $X$ use the canonical section of $nD$ to identify this bundle
with $-K_X$. In the logarithmic frame its weight is $(n+1)r$
plus a smooth function of $(z,v)$ up to $v=0$, since the dual
logarithmic frame acquires a factor $v^{n+1}$ in a regular frame
of $-K_Z+nD$. Adding $B$ preserves strict positivity and gives
$\psi_*$. Indeed $B=(1+e^{mr}b(z))^{1/(mc)}$ has first and second
$r$-derivatives asymptotic to $B/c$ and $B/c^2$, respectively.

\begin{lemma}\label{le:endgrowth}
For any complete normalized shrinker with $J\nabla f=cY$, set
\[
 e^{-\psi}=e^{-(f-2)}\omega^2/2 .
\]
Then $\omega_\psi=\omega$, $h_\psi=(f-2)/c$, and
$\psi\in\mathcal H$. More precisely,
\begin{equation}\label{uniqgrowth}
 f\asymp e^{r_\infty/c},\qquad \psi\asymp e^{r_\infty/c}.
\end{equation}
\end{lemma}

\begin{proof}
The curvature and moment identities follow from \eqref{eq}
and \eqref{ham}. Since $\nabla f=2c\partial_r$, the normalization
\eqref{norm} and nonnegativity of scalar curvature give
\[
 f_r=\frac{|\nabla f|^2}{2c}\le f/c .
\]
Integration on the rays yields $f\le Ce^{r/c}$.

To prove the lower bound, observe first that properness gives
$f\to\infty$ uniformly as $r\to\infty$. Hence
$\psi_r=(f-2)/c\to\infty$. For each $M>0$ we obtain a lower
bound $\psi\ge Mr-C_M$ in the logarithmic frames. In these frames
the reference volume is a constant multiple of the product of
base area, $dr$ and angular measure. Thus $r_\infty$ is square
integrable on the end for $d\mu=e^{-\psi}$.

Restrict to an end where $f>3$. Plurisubharmonicity gives
$\Delta_f r_\infty\ge-2c$, whereas \eqref{norm} gives
\[
 \Delta_f\log(f-2)=-2-\frac{|\nabla f|^2}{(f-2)^2}.
\]
Choose $C>0$ so that $v=(r_\infty-c\log(f-2)-C)_+$ vanishes
near the inner boundary. Its extension by zero is in $L^2(\mu)$
and is weakly $\Delta_f$-subharmonic. Testing with $\eta^2v$ for
a compactly supported Lipschitz cutoff $\eta$ yields
\[
 \int_X\eta^2|\nabla v|^2\,d\mu
 \le 4\int_X v^2|\nabla\eta|^2\,d\mu .
\]
Completeness supplies distance cutoffs tending to one with gradients
tending uniformly to zero. It follows that $v$ is constant, hence
zero. We obtain $f-2\ge e^{(r_\infty-C)/c}$ on the end. Integrating
$\psi_r=(f-2)/c$ now proves \eqref{uniqgrowth}. Finally,
$\psi_{rr}=f_r/c\le f/c^2$, as required.
\end{proof}

\subsection{Reduction at a regular level}
For any $\psi\in\mathcal H$, \eqref{trialgrowth} makes $h_\psi$
proper and bounded below. Its critical points are the fixed points,
and their moment values are prescribed by the action. Its range is
$[t_0,\infty)$. For a regular value $t>t_0$ define
\[
 U_t=\Cs\cdot h_\psi^{-1}(t),\qquad
 B_t=U_t/\Cs\simeq h_\psi^{-1}(t)/S^1 .
\]
The two limits in $Z$ of each nonfixed orbit determine its open
moment interval. An endpoint in $X$ contributes its fixed value,
and an endpoint in $D$ contributes $+\infty$. By \eqref{uniqrad}
the orbit meets the level precisely when $t$ belongs to that
interval. Consequently $U_t$ and its complex quotient $B_t$ are
independent of $\psi$.

In an equivariant projective embedding the two limits are projections
to the lowest and highest weight spaces occurring at the given
point. Membership in $U_t$ is therefore constructible. It is
also open in the analytic topology by transversality. Its complement
is Zariski closed, since a constructible subset of a complex variety
has the same closure in the analytic and Zariski topologies.
Real dilation identifies $U_t$ with $\R\times h_\psi^{-1}(t)$.
The action there is proper and locally free, so $B_t$ is a compact
orbifold curve.

In slice coordinates set
\[
 \beta_{\psi,t}(z)=\inf_{r\in\R}\{\psi(z,r)-tr\},\qquad
 \gamma_{\psi,t}=\ddc\beta_{\psi,t}.
\]
The minimizing radius is the unique solution of $h_\psi=t$ and
depends smoothly on $z$. Under the change of slice
$(z,w)\mapsto(\phi(z),g(z)w)$, with $g$ nowhere zero, the
logarithmic volume frame changes by the factor $\phi'(z)$ and
$r$ changes by $\log|g(z)|^2$. Thus the local reduced weights
differ on overlaps by pluriharmonic terms independent of $\psi$.
Their differences for two choices of $\psi$ are global functions.
This holds for every real regular value $t$.

Differentiation at the minimizing radius gives the coefficient
$\psi_{z\bar z}-\psi_{zr}\psi_{r\bar z}/\psi_{rr}$ of
$\gamma_{\psi,t}$. This Schur complement is positive and gives
the reduced K\"ahler form. Its area is independent of $\psi$ by
Stokes' theorem. For an invariant function $q$ integrable against
the measure on the left, the determinant formula gives
\begin{equation}\label{uniqdis}
 \int_X q\,e^{-ch_\psi}\frac{\omega_\psi^2}{2}
 =2\pi\int_{t_0}^\infty e^{-ct}
       \left(\int_{B_t}q_{\psi,t}\,\gamma_{\psi,t}\right)dt ,
\end{equation}
where $q_{\psi,t}$ is the descent of $q|_{h_\psi^{-1}(t)}$.
Indeed the radial Jacobian is $dt=\psi_{rr}\,dr$ and the angular
period is $2\pi$. Both sides in a finite slice chart carry the
same reciprocal group order. The finitely many critical levels
have measure zero.

In fact, for every $\psi\in\mathcal H$ we have
\begin{equation}\label{trialarea}
 \int_{B_t}\gamma_{\psi,t}=2\pi A(t)
 \qquad\text{at every regular value }t>t_0 .
\end{equation}
To see this, cut at a level $t$ above all critical values. The
escaping orbits recover the given pair $(Z,D)$ by the construction
following Definition~\ref{pair}. In the descent calculation of
Proposition~\ref{cutprop} the product weight is now
$\psi+|z|^2/2$, where $z$ denotes the auxiliary line coordinate.
Its moment for the anticanonical lift is $h_\psi+|z|^2/2-1$ by
definition of $h_\psi$. Thus the same polarization formula
\eqref{cutclass} gives reduced area $2\pi(\chi+dt)$ on $D$.
The affine variation on regular intervals and the local jumps
in Lemma~\ref{speed} depend only on the Hamiltonian action and
properness on the band. Descending through the critical values
proves \eqref{trialarea} without assuming existence of a soliton.

\subsection{Convexity of the logarithmic integral}
Fix $\psi_0,\psi_1\in\mathcal H$. On the annulus
$\mathcal A=\{1<|\zeta|<e\}$ write $s=\log|\zeta|$. Let $\Psi$ be
the upper semicontinuous regularization of the supremum of jointly
plurisubharmonic weights on the pullback of $-K_X$ to
$X\times\mathcal A$ whose boundary upper limits at $s=j$ are
at most $\psi_j$ for $j=0,1$. The maximum principle on each
vertical annulus gives the chord bound
$\Psi_s\le(1-s)\psi_0+s\psi_1$, which persists under regularization
by continuity of the chord. The envelope is invariant under the
two circles, so $\Psi_s(x)$ is convex in $s$ for each $x$.

For suitable $L,C>0$ the two weights
\[
 a_{\exp(-Ls/2)}^*\psi_0-Cs,\qquad
 a_{\exp(-L(1-s)/2)}^*\psi_1-C(1-s)
\]
are competitors. On the covering strip we can replace $s$ by
$\tau=\log\zeta$ inside the exponentials by circle invariance.
The resulting holomorphic pullbacks are plurisubharmonic. At the
opposite boundary, the shift $r\mapsto r-L$ reduces the leading
growth by $e^{-L/c}$. Choose $L$ large using \eqref{trialgrowth},
then $C$ large on the remaining compact set. These barriers show
that $\Psi$ is locally bounded and attains the prescribed boundary
values. Integrating the bound for $\psi_{j,r}$ along the shifts
and using the chord gives constants $C',\delta>0$ with
\begin{equation}\label{uniqbar}
 |\Psi_s-\psi_j|\le C'|s-j|B\ \text{on }X,\qquad
 \Psi_s\ge\delta e^{r/c}-C'\ \text{on the end}.
\end{equation}

\begin{lemma}\label{le:mass}
Set $I(s)=\int_X e^{-\Psi_s}$ and $F(s)=-\log I(s)$. Then $F$
is finite, continuous and convex on $[0,1]$. For the one-sided
derivatives $\alpha_0=\partial_s^+\Psi_0$ and
$\alpha_1=\partial_s^-\Psi_1$ we have
\[
 F'_+(0)=\frac{\int_X\alpha_0 e^{-\psi_0}}{I(0)},\qquad
 F'_-(1)=\frac{\int_X\alpha_1 e^{-\psi_1}}{I(1)}.
\]
\end{lemma}

\begin{proof}
The estimates \eqref{uniqbar} give continuity and both derivative
formulas by dominated convergence. For convexity choose a dense
affine open subset $O\subset X_{\reg}$ on which the canonical
bundle has a nowhere vanishing frame $\Theta$. Take a disk
$B_R(\tau_0)$ relatively compact in $0<\Re\tau<1$. On the Stein
manifold $O\times B_R(\tau_0)$ apply the sharp $L^2$ extension
theorem of Guan and Zhou \cite{GZ} in the form of
\cite[Theorem~0.1]{Ohsawa} to $\Theta$ on the central slice. Use
the weight $\Psi_\Theta$, the defining function $\tau-\tau_0$
and the constant auxiliary weight $-\log R^2$. Dividing the extended
form by $\Theta\wedge d\tau$ gives a holomorphic function $G$
with $G(\cdot,\tau_0)=1$ and
\[
 \int_{B_R(\tau_0)}\int_O |G|^2e^{-\Psi_{\Re\tau}}\,dA(\tau)
 \le \pi R^2 I(\Re\tau_0).
\]
Here $\mathrm i\,d\tau\wedge d\bar\tau=2dA$ for Euclidean area
$dA$. In smooth local frames the intrinsic density is locally
comparable to coordinate volume. Hence $G$ extends across
$(X_{\reg}\setminus O)\times B_R(\tau_0)$ by $L^2$ removability,
then across the quotient points by Hartogs' theorem on their
uniformizers.

Every invariant holomorphic function on $X$ is constant. Indeed
it is $\Cs$-invariant by holomorphicity and takes its values on
the fixed locus by passing to the limit as $\lambda\to0$. It is
constant on each of the finitely many compact fixed components,
and $X$ is connected. Averaging $G$ over the circle in $X$ thus
gives a holomorphic function $g(\tau)$ with $g(\tau_0)=1$ and
the same integral bound. Denote area average on the disk by
$\mathrm{Av}$. Subharmonicity of $\log|g|$ and Jensen's inequality
yield
\[
 \mathrm{Av}\log I(\Re\tau)
 \le \mathrm{Av}\log\!\bigl(|g(\tau)|^2 I(\Re\tau)\bigr)
 \le \log I(\Re\tau_0).
\]
Thus $F(\Re\tau)$ is subharmonic, which is equivalent to convexity
of $F$.
\end{proof}

\subsection{Comparison on the reduced curves}
Write $h_j=h_{\psi_j}$, $\beta_{j,t}=\beta_{\psi_j,t}$ and
$\gamma_{j,t}=\gamma_{\psi_j,t}$. On $B_t$ define the relative
energy of locally bounded plurisubharmonic weights with the same
transition terms by
\[
 E_t(u,v)=\tfrac12\int_{B_t}(u-v)(\ddc u+\ddc v).
\]
Integration by parts gives the cocycle identity
$E_t(u,v)+E_t(v,w)=E_t(u,w)$ and the bounds
\begin{equation}\label{curveenergy}
 \int_{B_t}(u-v)\ddc u\le E_t(u,v)
 \le\int_{B_t}(u-v)\ddc v .
\end{equation}
In fact, the rightmost integral minus the leftmost is the
Dirichlet integral of $u-v$. The computations for smooth weights
extend to locally bounded ones by local decreasing regularization
and the Bedford--Taylor product rule \cite{BT} on the finite charts.

\begin{lemma}\label{le:slopes}
For each regular value $t>t_0$,
\[
 \int_{B_t}(\alpha_0)_{\psi_0,t}\,\gamma_{0,t}
 \ \ge\ E_t(\beta_{1,t},\beta_{0,t})
 \ \ge\ \int_{B_t}(\alpha_1)_{\psi_1,t}\,\gamma_{1,t}.
\]
\end{lemma}

\begin{proof}
Fix $t$ and suppress it in the notation for the reduced weights.
Let $\beta$ be the plurisubharmonic envelope on
$B_t\times\mathcal A$ with boundary values $\beta_0,\beta_1$,
using the common pluriharmonic transition terms. The chord and
the barriers $\beta_j-C|s-j|$, for $C$ large, control the slopes at
both endpoints. Convexity in $s$ then gives a uniform Lipschitz
bound in that variable.

We explain the affinity of the energy in the presence of orbifold
points. In every uniformizing chart the envelope satisfies
$(\ddc_{z,\tau}\beta)^2=0$. Indeed, on a relatively compact ball
the local homogeneous Monge--Amp\`ere replacement
\cite[Proposition~9.1]{BT} majorizes $\beta$ and agrees with it
outside the ball. Taking the maximum of the translates under the
finite chart group, with the prescribed transition terms, gives
a competitor. The envelope property forces the replacement to equal
$\beta$. For the projection $\pi$ onto the annulus the
Bedford--Taylor product rule now gives
\[
 \ddc_\tau E_t(\beta_s,\beta_0)
 =\tfrac12\pi_*\!\left((\ddc_{z,\tau}\beta)^2
                      -(\ddc_{z,\tau}\beta_0)^2\right)=0 .
\]
Here $\beta_0$ is pulled back from the curve. To identify the
pushforward with the slice formula, take decreasing smooth local
regularizations. The products converge on the total space and
on each slice. Uniform local mass bounds on smaller charts give
dominated convergence for integration in the parameter. The slice
energy is continuous by \eqref{curveenergy}, the cocycle identity
and the uniform Lipschitz estimate. Hence rotational invariance
and the boundary values give
$E_t(\beta_s,\beta_0)=sE_t(\beta_1,\beta_0)$ for every $s$.

On $U_t\times\mathcal A$ the weight $\beta_s+tr$ is jointly
plurisubharmonic and transforms as a weight on $-K_X$. The
infimum defining each $\beta_j$ shows that
\[
 \beta_s+tr\le (1-s)(\beta_0+tr)+s(\beta_1+tr)
             \le (1-s)\psi_0+s\psi_1 .
\]
This local upper bound permits plurisubharmonic extension across
the analytic complement, also in the uniformizers. The extension
is a competitor, so $\Psi_s\ge\beta_s+tr$. At $s=j$ equality
holds on $h_j^{-1}(t)$. Restrict to the two levels and use
\eqref{curveenergy} and affinity to obtain
\begin{align*}
 \int_{B_t}\left(\frac{\Psi_s-\psi_0}{s}\right)_{\psi_0,t}
                   \gamma_{0,t}
 &\ge \frac1s\int_{B_t}(\beta_s-\beta_0)\gamma_{0,t}
 \ge E_t(\beta_1,\beta_0),\\
 \int_{B_t}\left(\frac{\psi_1-\Psi_s}{1-s}\right)_{\psi_1,t}
                   \gamma_{1,t}
 &\le \frac1{1-s}\int_{B_t}(\beta_1-\beta_s)\gamma_{1,t}
 \le E_t(\beta_1,\beta_0).
\end{align*}
Letting $s$ tend to the respective endpoints proves the assertion
by \eqref{uniqbar} and compactness of the levels.
\end{proof}

\subsection{Rigidity at a soliton endpoint}

The next estimate uses only positivity of the joint complex
Hessian and constancy of the mass. In particular, it requires
no second derivative of the envelope at the boundary.

Here $W^{1,2}(X,\mu_0)$ is defined by square integrability of the
function and its weak differential, measured using the metric
of $\omega_{\psi_0}$ and the density $\mu_0$.

\begin{lemma}[Endpoint estimate]\label{le:endpoint}
Suppose $I(s)=I(0)$ for $0\le s\le1$. Write
$d\mu_0=e^{-\psi_0}$ and $\alpha=\partial_s^+\Psi_0$. Then
$\alpha\in W^{1,2}(X,\mu_0)$ and
\[
 \int_X\alpha\,d\mu_0=0,\qquad
 \int_X|\bar\partial\alpha|_{\omega_{\psi_0}}^2\,d\mu_0
 \le\int_X\alpha^2\,d\mu_0 .
\]
\end{lemma}

\begin{proof}
The mean vanishes by Lemma~\ref{le:mass}. Put
$d_s=\Psi_s-\psi_0$ and $q_s=d_s-s\alpha$. Pointwise convexity
gives $q_s\ge0$. Constancy of $I$ gives
\[
 \int_Xq_s\,d\mu_0=\int_X(e^{-d_s}-1+d_s)\,d\mu_0 .
\]
By \eqref{uniqbar}, $|d_s|\le CsB$ and $|\alpha|\le CB$.
The integrand on the right divided by $s^2$ is bounded by
$C'B^2e^{CsB}$, integrable uniformly for sufficiently small $s$
by \eqref{trialgrowth}. Thus
\begin{equation}\label{uniqtaylor}
 \lim_{s\downarrow0}\frac{2}{s^2}\int_X q_s\,d\mu_0
 =\int_X\alpha^2\,d\mu_0 .
\end{equation}

Write $u=\Re\tau$ and let $V$ be a compactly supported smooth
orbifold $(1,0)$-field on $X$. Positivity of the complex Hessian
of $\Psi$ on $2\partial_\tau-V$ gives, in distributions,
\[
 \Psi''_u\ge
 2\Re\bigl(\bar\partial_x\Psi'_u(\bar V)\bigr)
 -(\Psi_u)_{i\bar j} V^i\bar V^j .
\]
Primes denote derivatives in $u$. Here the coefficients are
independent of $\Im\tau$, which we integrate out against a smooth
test function of integral one.

Pair the inequality in space with $\chi\,d\mu_0$, where
$0\le\chi\le1$ is smooth, compactly supported and equal to one
near $\operatorname{supp} V$. The right side is independent of
$\chi$. Denote this pairing by $H_V(u)$. Integrating by parts
in space in a finite cover of the support expresses $H_V$ in
terms of $\Psi_u$ and its first $u$-derivative against smooth
compactly supported coefficients. We may take the right derivative
as representative. By convexity and \eqref{uniqbar} it is locally
uniformly bounded and converges pointwise to $\alpha$ as
$u\downarrow0$. Also $\Psi_u\to\psi_0$ locally uniformly. Hence
\[
 \lim_{u\downarrow0}H_V(u)=
 2\Re\int_X\bar\partial\alpha(\bar V)\,d\mu_0
 -\int_X|V|^2_{\omega_{\psi_0}}\,d\mu_0 ,
\]
where the first term is a distributional pairing.

For fixed $0<s<1$ integrate against $2(s-u)/s^2$ on $(0,s)$.
This is justified by increasing approximation from inside the
interval, since the left side is a positive measure and $H_V$ is
bounded there. The one-dimensional convexity formula applied to
$u\mapsto\int_X\chi(\Psi_u-\psi_0)\,d\mu_0$ gives
\[
 \frac{2}{s^2}\int_X q_s\,d\mu_0
 \ge \frac{2}{s^2}\int_X\chi q_s\,d\mu_0
 \ge \frac{2}{s^2}\int_0^s(s-u)H_V(u)\,du .
\]
The first inequality uses $q_s\ge0$, so no derivatives of cutoffs
at infinity occur. Passing to the limit by \eqref{uniqtaylor} gives
\[
 2\Re\int_X\bar\partial\alpha(\bar V)\,d\mu_0
 -\int_X |V|^2_{\omega_{\psi_0}}\,d\mu_0
 \le\int_X\alpha^2\,d\mu_0 .
\]
Optimizing over complex multiples of $V$ and using density in
$L^2$ proves that the distribution $\bar\partial\alpha$ has the
asserted $L^2$ bound. Since $\alpha$ is real, this gives the
Sobolev assertion as well.
\end{proof}

\begin{proof}[Proof of Proposition~\ref{circleuniq}]
Take the two weights from Lemma~\ref{le:endgrowth}, so that
$d\mu_j=e^{-\psi_j}=e^{-ch_j}\omega_j^2/2$.
Their total masses coincide by \eqref{uniqdis} and
\eqref{trialarea}. Integrate the outer inequalities of
Lemma~\ref{le:slopes} against $2\pi e^{-ct}\,dt$. The endpoint
terms are absolutely integrable by \eqref{uniqbar} and
\eqref{trialgrowth}. Dividing by the common mass and using
Lemma~\ref{le:mass} gives $F'_+(0)\ge F'_-(1)$. Convexity forces
$F$ to be affine and $F(0)=F(1)$ makes it constant. Thus
Lemma~\ref{le:endpoint} applies.

For the reverse inequality take $P=\grad^{1,0}$ and
$L=-\Delta_{f_0}/2$ for $g_0$, with norms in $L^2(\mu_0)$.
For a compactly supported smooth real invariant function $v$,
pairing \eqref{matbochner} with $Pv$ gives
\[
 \|Lv\|_2^2=\|\bar\partial Pv\|_2^2+\|Pv\|_2^2.
\]
The range of $L$ on these tests is dense in the mean-zero
invariant subspace of $L^2(\mu_0)$. Indeed an invariant element
orthogonal to the range is weakly drift-harmonic by circle averaging,
hence smooth by elliptic regularity. Testing the harmonic equation
against the function times squared distance cutoffs shows that its
gradient vanishes, as in Lemma~\ref{le:endgrowth}. Thus for every
mean-zero real invariant $u\in W^{1,2}(X,\mu_0)$ we have
\[
 |\langle u,Lv\rangle|
 \le\|Pu\|_2\|Pv\|_2\le\|Pu\|_2\|Lv\|_2,
 \qquad \|u\|_2\le\|Pu\|_2 .
\]
Since $|Pu|=|\bar\partial u|$, equality holds for $\alpha$ by
Lemma~\ref{le:endpoint}.
Vary the squared inequality at $\alpha$ by invariant tests with
their means subtracted. The Euler equation is $L\alpha=\alpha$,
first for invariant tests and then for all tests by averaging.

Lemma~\ref{mat} gives a smooth representative of $\alpha$ with
holomorphic gradient. The Killing field $J\nabla\alpha$ commutes
with $Y$. Their flows generate a subgroup whose closure is a
connected compact abelian group of holomorphic isometries.
Rank one implies $J\nabla\alpha=kY$ for some $k\in\R$.
Both $\alpha$ and $h_0$ have mean zero, the latter by
\eqref{speedroot}, \eqref{uniqdis} and \eqref{trialarea}.
Consequently $\alpha=kh_0$ almost everywhere.

The pointwise derivative $\alpha$ is the infimum of the upper
semicontinuous quotients $(\Psi_s-\psi_0)/s$. It is therefore
upper semicontinuous, so $\alpha\ge kh_0$ everywhere by full
support of $\mu_0$. In a logarithmic orbit chart the restriction
$\Psi_s(z,r)$ is jointly convex in $(s,r)$ for fixed $z$ by
plurisubharmonicity and the two angular invariances. At radii
$r+O(s)$ its radial subgradients converge to $(\psi_0)_r=h_0$ as
$s\downarrow0$. Indeed one can bound them by the secant slopes at
$r\pm\epsilon$, pass to the limit by local uniform convergence,
and then let $\epsilon\downarrow0$. It follows that
\[
 \left.\frac{d}{ds}\right|_{0+}\Psi_s(z,r-ks)
 =\alpha(z,r)-kh_0(z,r)\ge0 .
\]
Convexity along this line gives
$a_{\exp(-k/2)}^*\psi_1\ge\psi_0$ on the locally free locus, hence
on $X$ by smoothness of the endpoints. Integrating the corresponding
inequality of densities gives equality because the total masses
coincide. Thus $a_{\exp(-k/2)}^*\psi_1=\psi_0$ pointwise. Taking
curvatures and using the normalized potentials gives the assertion
with $\lambda=\exp(k/2)$.
\end{proof}

\section{A variational criterion for existence}\label{var}

Let $(Z,D,a)$ be any candidate and fix the speed $c$ determined by
\eqref{speedroot}. We use the preceding comparison with only one
soliton endpoint. This gives an existence criterion on the smooth
class $\mathcal H$ defined by \eqref{trialgrowth}.

\subsection{The reduced energy}
By \eqref{uniqdis} and \eqref{trialarea}, every $\psi\in\mathcal H$
has the same weighted volume
\[
 V=\int_X e^{-ch_\psi}\frac{\omega_\psi^2}{2}
   =(2\pi)^2\int_{t_0}^\infty e^{-ct}A(t)\,dt
   =(2\pi)^2\mathcal V(c).
\]
This number is finite and positive since $A$ is positive and
piecewise affine on $(t_0,\infty)$ with finitely many breaks.
With reference weight $\psi_*\in\mathcal H$ as constructed in
Section~\ref{unique}, define the weighted Ding functional by
\[
 \mathcal D(\psi)=-\log\int_X e^{-\psi}
 -\frac{2\pi}{V}\int_{t_0}^\infty e^{-ct}
              E_t(\beta_{\psi,t},\beta_{\psi_*,t})\,dt .
\]
The first integral is finite by \eqref{trialgrowth}. For the second,
the reduced energy depends smoothly on $t$ in each regular interval.
Indeed the orbit intervals have endpoints in a fixed finite set
together with $+\infty$, so $U_t$ stays fixed there and the minimizing
radii vary smoothly. Evaluate the two infima at each other's
minimizing radii. The difference $\beta_{\psi,t}-\beta_{\psi_*,t}$
is bounded between the values of $\psi-\psi_*$ on the two sections
of the real dilation orbits cut out by the levels. For bounded $t$
both levels lie in fixed compact sublevels. For large $t$ we have
$e^{r/c}\asymp t$ on both levels by \eqref{trialgrowth}. Hence
\[
 |E_t(\beta_{\psi,t},\beta_{\psi_*,t})|
 \le C(1+|t|)\,2\pi A(t).
\]
This proves absolute convergence. The cocycle identity shows that
a change of reference weight adds a constant to $\mathcal D$.
Moreover $\mathcal D(\psi+C)=\mathcal D(\psi)$, since adding $C$
to the reduced weight increases its relative energy by
$2\pi C A(t)$.

\subsection{Minimizers and shrinkers}
\begin{proposition}\label{varcrit}
The complement $X$ carries a complete normalized shrinker with
$J\nabla f=cY$ if and only if $\mathcal D$ attains its infimum on
$\mathcal H$. The curvatures of its minimizing weights are precisely
the K\"ahler forms of these shrinkers.
\end{proposition}

\begin{proof}
Suppose first that a shrinker exists. Its weight $\psi_0$ from
Lemma~\ref{le:endgrowth} belongs to $\mathcal H$ and satisfies
$e^{-\psi_0}=e^{-ch_0}\omega_0^2/2$. Compare $\psi_0$ with an
arbitrary $\psi_1\in\mathcal H$ using the envelope of
Section~\ref{unique}. Since $I(0)=V$, Lemmas~\ref{le:mass}
and~\ref{le:slopes} together with \eqref{uniqdis} give
\[
 F(1)-F(0)\ge F'_+(0)\ge
 \frac{2\pi}{V}\int_{t_0}^\infty e^{-ct}
                E_t(\beta_{1,t},\beta_{0,t})\,dt .
\]
The cocycle identity yields $\mathcal D(\psi_1)\ge\mathcal D(\psi_0)$.

Conversely, suppose $\psi$ minimizes $\mathcal D$. For every smooth
compactly supported real invariant function $v$, the weights
$\psi+\epsilon v$ belong to $\mathcal H$ for small $|\epsilon|$.
At a regular value $t$ differentiation of the infimum gives
\[
 \left.\frac{d}{d\epsilon}\right|_0\beta_{\psi+\epsilon v,t}
 =v_{\psi,t},
\]
since $\partial_r(\psi-tr)$ vanishes at the minimizing radius.
Integration by parts on $B_t$ gives the first variation of the
relative energy as $\int_{B_t}v_{\psi,t}\gamma_{\psi,t}$.
The derivative is bounded throughout the variation by
$2\pi A(t)\|v\|_\infty$. We may therefore differentiate under
the integral. By \eqref{uniqdis} stationarity is equivalent to
\[
 \frac{e^{-\psi}}{\int_X e^{-\psi}}
 =\frac{e^{-ch_\psi}\omega_\psi^2}{2V}.
\]
Indeed the equality against invariant tests extends to all tests
by circle averaging. Taking logarithms in each chart and applying
$-\ddc$ yields $\rho_{\omega_\psi}+\ddc f=\omega_\psi$ for
$f=2+ch_\psi$. Since $\nabla f=-cJY$ is real holomorphic,
\eqref{eq} follows. With respect to the left density the divergence
of $\nabla f$ is $-2ch_\psi$ by definition of $h_\psi$. With
respect to the right density it is $\Delta_f f$. This gives
$\Delta_f f=4-2f$ and hence \eqref{norm}.

The function $f$ is proper and bounded below. By \eqref{uniqrad}
and \eqref{trialgrowth}, on the end
\[
 |\nabla f|^2=2c^2\psi_{rr}\le Ce^{r/c}\le C'f .
\]
For $C_0$ large, $\sqrt{f+C_0}$ is proper and Lipschitz. Every
Cauchy sequence thus lies in a compact sublevel, proving completeness.
Finally any compact torus of holomorphic isometries containing the
given circle commutes with its complexification. It extends across
$D$ and lies in the identity component of the centralizer in
Definition~\ref{pair}. This component is $a(\Cs)$, so the rank
is one.
\end{proof}

\begin{proof}[Conclusion of the proof of Theorem~\ref{main}]
Sections~\ref{compact} and~\ref{toric} prove parts \textup{(A)}
and \textup{(B)}. In rank one, Sections~\ref{completion} and~\ref{cut}
associate a candidate triple to each shrinker and determine its
speed by \eqref{speedroot}. An equivariant isomorphism of triples restricts
to an equivariant biholomorphism of complements, and the extension
across the fixed divisor proves the converse. The class
$\mathcal H$ and the reduced energy are preserved by these
identifications, up to the choice of reference weight. Thus
attainment is well defined on equivalence classes.
Proposition~\ref{varcrit} identifies the image in \textup{(C)},
and Proposition~\ref{circleuniq} gives injectivity.
Compactness and the rank of the holomorphic isometry group
separate the three cases.
\end{proof}

\section{Covers and examples}\label{examples}

\subsection{The developable case}
We first describe the role of the smooth classification. All
coverings in this subsection are orbifold coverings unless the
base is explicitly a regular locus.

\begin{proposition}\label{quotients}
Every developable noncompact shrinker in Theorem~\ref{main}
is a finite quotient of one of the following normalized
smooth shrinkers.
\begin{enumerate}[label=\textup{(\roman*)}]
\item The Gaussian shrinker on $\C^2$.
\item The Feldman--Ilmanen--Knopf shrinker on
$\operatorname{Bl}_0\C^2$ \cite{FIK}.
\item The product shrinker on $\PP^1\times\C$.
\item The Bamler--Cifarelli--Conlon--Deruelle shrinker on
the blowup of $\PP^1\times\C$ at one point \cite{BCCD}.
\end{enumerate}
The allowed groups are finite groups of potential-preserving
holomorphic isometries that act freely outside a discrete set
and have at least one nontrivial stabilizer. Two such quotients
are equivalent precisely when a potential-preserving
biholomorphic isometry of the covering models conjugates
their groups.
\end{proposition}

\begin{proof}
The universal orbifold cover of a developable orbifold is smooth.
Its deck group is finite by \cite{LZ}, as recalled in
Section~\ref{basic}. The lifted metric is complete, so the
classification of Li and Wang \cite[Theorem~1.1]{LW} applies at
the scale of \eqref{eq}.

To identify the potentials on a smooth model, let $f_0,f_1$
be two normalized potentials for the same metric and put
$P=\nabla(f_1-f_0)$. Since $P$ is parallel,
$\Ric_g(P,\cdot)=0$ and \eqref{eq} gives
$\nabla_P\nabla f_0=P$. The complete flow $\phi_s$ of $P$
consists of holomorphic isometries. As
$[P,\nabla f_0]=P$, we have
$\phi_s^*\nabla f_0=\nabla f_0+sP$. At $s=1$ the gradients
agree, and \eqref{norm} implies $\phi_1^*f_0=f_1$.

Conversely, each indicated quotient inherits the shrinker
equation and completeness. All four models are simply connected.
A biholomorphic isometry of quotients therefore lifts to their
universal covers and conjugates the deck groups. Conversely, a
conjugating isometry descends.
\end{proof}

We will use a simple obstruction to developability. Suppose
$|\pi_1(X_{\reg})|=N<\infty$ and $X$ has a singular point
with local group of order greater than $N$. If a connected
smooth cover existed, deleting the preimage of the singular
locus would give a connected ordinary cover of $X_{\reg}$.
Indeed the deleted set is closed and discrete in a real
four-manifold. The degree of this cover is at most $N$, whereas
a single local sheet over a singular chart contributes the full
order of its local group over the punctured chart. This is
impossible.

\begin{example}[A compact example]\label{nocover}
The weighted projective plane $\PP(1,1,m)$, $m\geq2$, has one
singular point of type $\frac1m(1,1)$. Projection to the first
two coordinates exhibits its regular locus as a line bundle
over $\PP^1$. It is therefore simply connected. The surface is
nondevelopable and carries a compact toric shrinker by \cite{SZhu}.
\end{example}

\subsection{Cyclic and binary dihedral singularities}
A smooth vertex of a toric surface supplies an open chart
isomorphic to $\C^2$. Its inclusion into the regular locus
induces a surjection on fundamental groups. Indeed, a based loop
can be moved off the analytic complement by transversality to
its smooth strata, all of real codimension at least two.
Consequently the regular locus is simply connected whenever
there is such a vertex.

\begin{proof}[Proof of Theorem~\ref{families}\textup{(i)}]
For $m\geq2$ let
\[
 P_m=\{(x,y)\in\R^2:x\geq-1,\ y\geq-1,\ -mx+y\geq-1\}.
\]
The consecutive inward normals $(1,0),(0,1),(-m,1)$ have
successive determinants $1,m$. In the basis of the second
vertex sublattice, $(1,0)$ has coordinates $(1/m,-1/m)$.
Thus $X_{P_m}$ has a single singularity, of type
$\frac1m(1,-1)=A_{m-1}$. Theorem~\ref{main}\textup{(B)}
gives a complete rank-two shrinker. The first vertex is smooth,
so the regular locus is simply connected. The covering
obstruction above applies.
\end{proof}

\begin{proof}[Proof of Theorem~\ref{families}\textup{(ii)}]
Put $k=n-2\geq2$ and consider the polygon
\[
 Q_k=\{(x,y)\in\R^2:-1\leq y\leq1,\ x\geq-1,\ x+2ky\geq-1\}.
\]
Its consecutive inward normals are
\[
 v_0=(0,-1),\qquad v_1=(1,0),\qquad
 v_2=(1,2k),\qquad v_3=(0,1).
\]
The three determinants are $1,2k,1$. By
Theorem~\ref{main}\textup{(B)}, the toric surface $M_k=X_{Q_k}$
carries a complete shrinker. Its only singular point $p$
corresponds to the cone spanned by $v_1,v_2$. On the associated
chart we have
\[
 U=\C^2/\Gamma,\qquad
 \Gamma=\langle\gamma\rangle,\qquad
 \gamma(z_1,z_2)=(\zeta z_1,\zeta^{-1}z_2),\qquad
 \zeta=e^{\pi\mathrm i/k}.
\]
Indeed, the map to the dense torus in the original lattice
coordinates is $(z_1,z_2)\mapsto(z_1z_2,z_2^{2k})$.

\smallskip
\noindent\emph{An isometric involution.}
On the cocharacter lattice let
\[
 L=\begin{pmatrix}1&0\\2k&-1\end{pmatrix}.
\]
This involution interchanges $v_0,v_3$ and $v_1,v_2$.
It preserves the fan, and $L^{\mathsf T}Q_k=Q_k$. By uniqueness
in \eqref{bary}, $Lb=b$. Pull the shrinker back by a positive
real torus element so that the potential in \eqref{toricMA}
satisfies $D\varphi(0)=0$. This fixes the translation because
$0\in Q_k^\circ$ and $D\varphi$ is a diffeomorphism. In these
coordinates $\varphi\circ L$ satisfies the same equation and
normalization as $\varphi$. Indeed $|\det L|=1$, its gradient
image is $L^{\mathsf T}Q_k^\circ$, and $Lb=b$. Uniqueness up
to translation from Section~\ref{toric} gives
$\varphi\circ L=\varphi$. The toric automorphism induced by $L$
therefore preserves both the metric and $f$.

On the chart $U$ this automorphism lifts to the interchange of
$z_1$ and $z_2$. Composing it with the compact torus element
$(-1,1)$ in the original torus basis gives the lift
\[
 S(z_1,z_2)=(z_2,-z_1).
\]
In fact the resulting map on the dense torus is
$(u,v)\mapsto(-u,u^{2k}/v)$. We have
$S^2=-I=\gamma^k$ and $S\gamma S^{-1}=\gamma^{-1}$.
Thus $S$ induces a global isometric involution $\sigma$ of $M_k$.
Every cone whose orbit lies outside $U$ is exchanged with a
different cone. A fixed point in $U$ lifts to a fixed vector of
some $\gamma^j S$. Since $(\gamma^j S)^2=-I$, this vector is zero.
Thus $\operatorname{Fix}(\sigma)=\{p\}$.

\smallskip
\noindent\emph{The singularity and the rank.}
The quotient $Y_k=M_k/\langle\sigma\rangle$ inherits a complete
shrinker. Its only singular point has local group
$G=\langle\gamma,S\rangle\subset\mathrm{SU}(2)$, a binary
dihedral group of order $4k$. To identify the analytic type
directly, put $a=z_1z_2$, $b_1=z_1^{2k}$ and $b_2=z_2^{2k}$.
These generate the $\Gamma$-invariant ring with relation
$b_1b_2=a^{2k}$. The involution changes the sign of $a$ and
interchanges $b_1,b_2$. Its invariants are generated by
\[
 U_1=a^2,\qquad U_2=b_1+b_2,\qquad U_3=a(b_1-b_2),
 \qquad U_3^2=U_1U_2^2-4U_1^{k+1}.
\]
Indeed any polynomial reduces uniquely to a sum of a polynomial
in $a,U_2$ and $(b_1-b_2)$ times another such polynomial.
Invariance makes the first coefficient even in $a$ and the
second odd. This gives the displayed presentation, which is
the $D_{k+2}$ equation after rescaling. Since $G$ is nonabelian
for $k\geq2$ and all local groups in rank two are cyclic,
$Y_k$ has rank one.

\smallskip
\noindent\emph{The covering obstruction.}
The two outer vertices are smooth, so $M_k\setminus\{p\}$ is
simply connected. Its free double quotient is $(Y_k)_{\reg}$,
whence $\pi_1((Y_k)_{\reg})\simeq\Z/2\Z$. By
Theorem~\ref{algebraicity} and Remark~\ref{groups},
\[
          \pi_1(|Y_k|)=1,\qquad
          \pi_1^{\mathrm{orb}}(Y_k)\simeq\Z/2\Z .
\]
The local group has order $4k>2$. The obstruction in the
preceding subsection excludes a smooth orbifold cover.
\end{proof}

\begin{corollary}[Weighted volume of the dihedral family]\label{Dvolume}
For $Y_k$ the primitive moment coordinate pulls back to
$t=x+ky$ on $Q_k$. Its density and weighted volume are
\[
 A(t)=\min\!\left\{\frac{t+1}{k},1\right\}\quad(t>-1),
 \qquad
 \mathcal V(z)=\frac{e^z(1-e^{-kz})}{kz^2}\quad(z>0).
\]
In particular the soliton speed is the unique positive solution of
\[
                    1+\frac{k}{e^{kc}-1}=\frac{2}{c}.
\]
\end{corollary}

\begin{proof}
The fixed lattice of $L$ is generated by $(1,k)$. The
corresponding circle commutes with $\sigma$ and descends
effectively. Indeed an element acting trivially downstairs
would act on the connected double cover of the regular locus
as either the identity or $\sigma$, and $\sigma$ has nontrivial
linear part on the dense torus. The vector $b$ is a positive
multiple of $(1,k)$ by $Lb=b$ and positivity on the recession
ray. The canonical normalization \eqref{ham} is preserved under
the local isometries of the cover. In coordinates $(t,y)$ the
lattice area form is $dt\,dy$ and the polygon is given by
$|y|\leq1$ and $t\geq-1+k|y|$. The interval at height $t$
has length $2\min\{(t+1)/k,1\}$. Dividing by the covering degree
gives $A(t)$. Its Laplace transform gives $\mathcal V$, and
logarithmic differentiation together with strict convexity
gives the asserted characterization of $c$.
\end{proof}

In particular, the completed triples of the surfaces $Y_k$ give
examples for which the infimum in Proposition~\ref{varcrit} is
attained. Existence follows from the isometric quotient construction.
The volume calculation determines the speed of the resulting metric.

\subsection{The affine bases of the two families}

For the cyclic examples the recession cone of $P_m$ is
\[
 C_{P_m}=\{(a,b):a\ge0,\ b\ge ma\}
       =\R_{\ge0}(1,m)+\R_{\ge0}(0,1).
\]
The two generators form a lattice basis. Thus \eqref{toricbase}
identifies $B_{X_{P_m}}$ with $\mathbb A^2$. The map to this
base is the toric subdivision obtained by inserting the ray
$(0,1)$ between $(1,0)$ and $(-m,1)$. It contracts a single
irreducible curve, and the boundary of the cut has $D^2>0$.

For the dihedral examples, $C_{Q_k}=\R_{\ge0}(1,0)$.
In the coordinates $(u,v)=(z_1z_2,z_2^{2k})$ used above,
\eqref{toricbase} gives
$\Gamma_{\mathrm{alg}}(M_k,\mathcal O_{M_k})=\C[u]$.
The primitive circle $(1,k)$ commutes with $\sigma$ and acts
effectively on the quotient. Pullback identifies the holomorphic
functions on $Y_k$ that are finite under this circle with the
$\sigma$-invariant circle-finite holomorphic functions on $M_k$.
Indeed, invariant holomorphic functions descend through a finite
quotient, and pullback is injective and intertwines both actions.
Applying Proposition~\ref{finitefunctions} to both surfaces
and using $\sigma^*u=-u$, we find
\[
 \Gamma_{\mathrm{alg}}(Y_k,\mathcal O_{Y_k})
       =\C[u]^{\langle\sigma\rangle}=\C[u^2].
\]
Thus $B_{Y_k}\simeq\mathbb A^1$ with coordinate $s=u^2$ and
$D^2=0$. The circle has weight two on $s$, so the fiber at
infinity is $2D$ by Corollary~\ref{multiplicity}. Its prediction
$A(t)=1$ for large $t$ agrees with Corollary~\ref{Dvolume}.

\subsection{Two further rank-one calculations}
The next two examples illustrate the distinction between computing
the speed of an existing metric and determining the only possible
speed for a candidate action.

\begin{example}[A Gaussian quotient]\label{gaussian}
Let $\Gamma\subset\mathrm{SU}(2)$ be finite and nonabelian.
It acts freely off the origin. The Euclidean metric and
$f=|z|^2/2$ descend to $\C^2/\Gamma$. Every holomorphic isometry
lifts and fixes the origin. The identity component of the unitary
normalizer centralizes the finite group $\Gamma$. Since its
representation is irreducible, Schur's lemma shows that this
component is the scalar circle. Thus the quotient has rank one.

Radial contraction makes the underlying space contractible.
The regular locus retracts onto $S^3/\Gamma$, so
Remark~\ref{groups} gives
$\pi_1^{\mathrm{orb}}(\C^2/\Gamma)\simeq\Gamma$.

Let $\ell=|\Gamma\cap S^1|$, where $S^1$ acts by scalars.
The primitive generator downstairs lifts with weights
$(1/\ell,1/\ell)$. For $h=(|z|^2/2-2)/\ell$, Gaussian integration
gives
\[
 \mathcal V(s)=\frac{\ell^2}{|\Gamma|}\frac{e^{2s/\ell}}{s^2},
 \qquad s>0 .
\]
The minimum occurs at $c=\ell$, in agreement with the period
of $J\nabla f$ on the quotient.

More generally, suppose the minimum of a rank-one shrinker
is an isolated point and there are no saddles. Every backward
orbit converges to the minimum, since properness confines it
to a compact sublevel and all its limit points are critical.
The positive weights contract a linearizing chart under backward
dilation. This chart extends by the flow to an equivariant map
$\C^2/\Gamma\to X$. The map is surjective because every backward
orbit enters the chart, and injective because any two preimages
can be contracted into the same chart. It is thus a
biholomorphism. The lifted shrinker on $\C^2$ is Gaussian
by \cite[Theorem~1.1]{LW}.
\end{example}

\begin{example}[Candidates from binary forms]\label{binary}
Let $P_k(x,y)$ be a square-free binary form of degree $k\geq3$.
Consider the surface and action
\[
 \begin{aligned}
 X_k&=\{P_k(x,y)=sw\}\subset
       \PP(1,1,k)_{[x:y:w]}\times\mathbb A^1_s,\\
 a_\lambda([x:y:w],s)&=([x:y:\lambda^{-1}w],\lambda s).
 \end{aligned}
\]
The chart $w=1$ is $\C^2/\mu_k$ with scalar action and
$s=P_k(x,y)$. The other charts are smooth because the roots
are simple. Over $s\ne0$, the coordinates $([x:y],s)$ give an
isomorphism with $\PP^1\times\Cs$. Extend this product across
$s=\infty$ to obtain a surface $Z_k$ with fixed fiber
$D\simeq\PP^1$ of normal weight $-1$. The projection to
$\PP^1_s$ is proper, as one sees on the two standard affine
charts of the base. By adjunction,
$\mathcal O_{X_k}(-K_{X_k})\simeq\mathcal O_{X_k}(2)$ as
reflexive sheaves. This and the product chart at infinity give
relative ampleness of $-K_{Z_k}$. As $D$ is the pullback of a
point, it is nef, $D^2=0$, and $-K_{Z_k}+nD$ is ample for
$n\gg1$. Thus $Z_k$ is projective. The product description shows
that it is rational.

We check the centralizer condition of Definition~\ref{pair}.
The projection to $\mathbb A^1$ is proper with connected fibers
and normal base. Stein factorization gives
$\Gamma_{\mathrm{alg}}(X_k,\mathcal O_{X_k})=\C[s]$. Any algebraic automorphism
commuting with the action sends $s$ to a scalar multiple of $s$.
After composition with an element of $a(\Cs)$, it fixes the base.
On $\PP^1\times\Cs$ equivariance then makes its restriction to
each fiber the same element of $\mathrm{PGL}_2$. The roots of
$P_k$ are precisely the directions whose limits as $s\to0$ are
smooth fixed points. All other directions limit to the singular
vertex. Hence this element permutes the roots. The stabilizer
of an unordered set of at least three distinct points is finite,
and restriction to the dense product is faithful. The connected
centralizer in $\Aut(Z_k,D)$ is therefore $a(\Cs)$.

The vertex has weights $(1/k,1/k)$. At each of the $k$ remaining
fixed points the local coordinates $w,s$ have weights $(-1,1)$,
since a simple root allows one to eliminate the base coordinate
on $\PP^1_{[x:y]}$. Thus $t_0=-2/k$ and all saddles are at
$t=0$. Since $\chi=2$, formula \eqref{dh} gives
\[
 A(t)=
 \begin{cases}
  2+kt,&-2/k<t<0,\\
  2,&t\geq0.
 \end{cases}
\]
This verifies the remaining conditions of Definition~\ref{pair}.
By \eqref{localization} the weighted volume and the equation
for its minimizer are
\[
 \mathcal V(z)=\frac{k}{z^2}\bigl(e^{2z/k}-1\bigr),
 \qquad (k-c)e^{2c/k}=k.
\]
There is exactly one positive root. It determines the only
possible speed for the prescribed action. We leave open whether
$\mathcal D$ attains its infimum for these triples.
\end{example}

\end{document}